\documentclass[hidelinks,onefignum,onetabnum]{siamart251216}
\usepackage{amssymb}
\usepackage{graphicx}
\usepackage{pifont}
\usepackage{epstopdf}
\ifpdf
  \DeclareGraphicsExtensions{.pdf,.png,.jpg,.eps}
\else
  \DeclareGraphicsExtensions{.eps}
\fi

\usepackage{amssymb}
\usepackage{verbatim}
\usepackage{mathrsfs}
\usepackage{mathtools}
\usepackage{booktabs}
\usepackage{array}
\newcolumntype{L}[1]{>{\raggedright\arraybackslash}p{#1}}
\usepackage{url}
\usepackage{pgf,tikz}
\usepackage{bbm}
\usepackage{extarrows}
\usetikzlibrary{arrows}
\usepackage{algorithmic} 
\usepackage{commath}

\usepackage{ dsfont }
\usepackage{listings}
\usepackage{bbm}
\usepackage{ dsfont }
\usepackage{enumerate}
\usepackage{todonotes}
   \usepackage{pgfplots}
    \pgfplotsset{compat=1.11}

\renewcommand{\Delta}{\triangle}

\definecolor{darkblue}{rgb}{0,0,0.7}

\definecolor{darkgreen}{rgb}{0.01,0.75,0.24}

\def \Ee[#1]{\mathcal{E}^{\text{{#1}}}}

\def\pa[#1,#2]{\frac{\partial {#1}}{\partial {#2}} }

\def\idom[#1,#2,#3]{\int_{#1}\hspace{1pt} {#2} \hspace{1pt} \text{d}{#3}}
\def\res[#1,#2]{\left.{#1}\right|_{#2}}

\def\var[#1,#2]{\langle \delta \mathcal{E}^{\text{{#1}}}({#2}),v\rangle}
\def\vars[#1,#2,#3]{\langle \delta^2\mathcal{E}^{\text{{#1}}}({#2})v,{#3}\rangle}
\def\vard[#1,#2,#3,#4]{\langle \delta\mathcal{E}^{\text{{#1}}}({#2})-\delta\mathcal{E}^{\text{{#3}}}({#4}),v\rangle}

\newcommand{\be}{\begin{equation}}
\newcommand{\en}{\end{equation}}
\newcommand{\ben}{\begin{equation*}}
\newcommand{\enn}{\end{equation*}}
\newcommand{\bea}{\begin{aligned}}
\newcommand{\ena}{\end{aligned}}

\def\ba#1\ena{\begin{align}#1\end{align}}
\def\ban#1\enan{\begin{align*}#1\end{align*}}

\DeclarePairedDelimiterX\Set[2]{\lbrace}{\rbrace}%
{ #1 \,:\, #2 }                                         

\DeclareMathOperator*{\argmin}{arg\,min}

\newsiamthm{thm}{Theorem}
\newsiamthm{Theorem}{Theorem}
\newsiamthm{lem}{Lemma}
\newsiamthm{cor}{Corollary}
\newsiamthm{prop}{Proposition}
\newsiamthm{defn}{Definition}
\newsiamthm{conj}{Conjecture}
\newsiamthm{assumption}{Assumption}
\newsiamthm{assumptions}{Assumptions}
\newsiamremark{remark}{Remark}
\newsiamremark{example}{Example}
\crefname{thm}{Theorem}{Theorems}
\crefname{Theorem}{Theorem}{Theorems}
\crefname{lem}{Lemma}{Lemmas}
\crefname{cor}{Corollary}{Corollaries}
\crefname{prop}{Proposition}{Propositions}
\crefname{defn}{Definition}{Definitions}
\crefname{assumption}{Assumption}{Assumptions}
\crefname{remark}{Remark}{Remarks}
\crefname{example}{Example}{Examples}

\headers{SDIR with repeated measurements}{H. Bajpai, N. K. Chada, and L. Mertz}

\title{Pseudo-Contractive Denoising in Iterative Regularization with Statistical Early Stopping\thanks{Submitted to the editors DATE.
\funding{NKC is supported by an EPSRC-UKRI AI for Net Zero Grant: ``Enabling CO2 Capture And Storage Projects Using AI'' (grant EP/Y006143/1), and by a City University of Hong Kong Start-up Grant, project number 7200809.}}}

\author{Harshit Bajpai\thanks{Department of Mathematics, Indian Institute of Technology Roorkee, India
  (\email{bajpaiharshit87@gmail.com}).}
\and Neil K. Chada\thanks{Department of Mathematics, City University of Hong Kong, 83 Tat Chee Avenue, Hong Kong SAR
  (\email{neilchada123@gmail.com}, \email{lmertz@cityu.edu.hk}).}
\and Laurent Mertz\footnotemark[3]}

\usepackage{caption}

\ifpdf
\hypersetup{
  pdftitle={Pseudo-Contractive Denoising in Iterative Regularization with Statistical Early Stopping},
  pdfauthor={H. Bajpai, N. K. Chada, and L. Mertz}
}
\fi

\begin{document}

\maketitle

\begin{abstract}
Many inverse problems allow the same measurement to be repeated, and averaging the repeated data reduces the noise even when its level is unknown. We propose \texttt{SDIR}, a statistical denoiser-driven iterative regularization method for nonlinear inverse problems that exploits such data. Each iteration combines a gradient step on the averaged data with a denoising step whose weight adapts to the current data misfit, and the iteration is stopped by a \textcolor{black}{statistical} discrepancy principle in which the unknown noise level is estimated from the spread of the measurements. Unlike existing regularization theory for denoiser-based methods, our analysis does not require the denoiser to be differentiable, to have a symmetric Jacobian or to be contractive. It only requires the denoiser to be pseudo-contractive, a mild monotonicity condition that can be enforced when training neural network denoisers. We prove \textcolor{black}{the monotonicity of the iterates, pathwise and mean-square stability and show} that the method terminates with probability tending to one and that its output converges as the number of measurements grows, without knowledge of the noise level. We also show that the denoiser need not leave the exact solution unchanged, provided that its influence decays over the iterations. Numerical experiments on image deblurring with a learned denoiser, phaseless tomography and an eikonal travel-time problem show that \texttt{SDIR} is as accurate as the same method given the exact noise level. This improves on the use of a single measurement, and matches fixed-weight denoiser methods with far fewer iterations.
\end{abstract}

\begin{keywords}
denoising, inverse problems, iterative regularization, \textcolor{black}{statistical discrepancy principle}, pseudo-contractive operators
\end{keywords}

\begin{MSCcodes}
65J20, 47J06, 68U10, \textcolor{black}{62L20}
\end{MSCcodes}

\section{Introduction}

\noindent Inverse problems are concerned with estimating a quantity of interest from indirect observations. They arise in numerous applications, including seismic imaging, medical tomography and atmospheric sounding. Mathematically, one seeks to recover an unknown parameter $u$ from noisy indirect measurements
$$
v^\sigma = \mathcal{G}(u) + \eta,
$$
where $\mathcal{G}: \operatorname{dom}(\mathcal{G}) \subseteq U \to V$ is a forward operator (often nonlinear and ill-posed) between Hilbert spaces $U$ and $V$ with the usual inner product $\langle \cdot, \cdot \rangle$ and corresponding norm $\|\cdot\|$. Furthermore, $\eta$ represents measurement noise and $\sigma$ its level, i.e. $\|\eta\| \leq \sigma$. As the problem is ill-posed, small perturbations in the data can lead to arbitrarily large errors in the solution, hence regularization is required.

Classical regularization methods impose hand-crafted penalty terms that promote smoothness or sparsity. While mathematically tractable, these functionals often fail to capture the statistical structure of real-world signals, such as natural images or geological layers. A recent paradigm shift is \emph{Regularization by Denoising} (RED)~\cite{REM17}. Instead of employing an explicit regularizer within the conventional variational framework~\cite{SGGHL09},
$$
u_\omega^\sigma := \argmin_{u \in \operatorname{dom}(\mathcal{G})} \left\{ \|\mathcal{G}(u) - v^\sigma\|^2 + \omega \mathfrak{R}(u) \right\},
$$
RED incorporates a denoiser $D(\cdot)$ by defining the regularization functional implicitly through
$$
\mathfrak{R}_{\mathrm{red}}(u) = \frac{1}{2}\langle u, u - D(u)\rangle.
$$
The intuition is that a denoiser leaves clean signals essentially unchanged. Specifically, if $u$ is clean, then $\Psi(u):= u-D(u)\approx 0$ and $\mathfrak{R}_{\mathrm{red}}(u)$ is small. This approach exploits powerful pre-trained denoisers, such as BM3D and DnCNN~\cite{ZZCMZ17}, without requiring an explicit prior model. The original RED framework, however, relies on restrictive assumptions, namely differentiability of the denoiser and symmetry of its Jacobian, which are typically violated by modern denoisers, see~\cite{RS18}. These limitations were later addressed through score-matching by denoising~\cite{RS18} and fixed-point formulations~\cite{CEM21}, but convergence of such RED-based approaches as regularization methods, i.e.\ as the noise vanishes, have not been established. In~\cite{HMSS25}, the authors proposed a spectral filtering strategy for learned linear denoisers within the plug-and-play (PnP) framework~\cite{VBW13} and established a convergent regularization theory for such methods. Further related developments can be found in~\cite{EH24,OHH23, SC25}. PnP approaches still suffer from the absence of an explicit regularization functional and from the difficulty of parameter selection. Convergence of PnP iterations to a fixed point has been shown for denoisers satisfying various Lipschitz-type conditions~\cite{RLWY19,HLP22,PRTW21}. These are optimization results for a fixed noise level, not regularization results.

To address these issues, the recent work~\cite{BGJJ26} introduced the \texttt{DDIR} (denoiser-driven iterative regularization) framework, an iterative regularization method based on an explicit regularization functional induced by an averaged denoiser, with early stopping as the regularization parameter. To the best of our knowledge, it is the first work establishing stability and convergence of an iterative regularization method that incorporates a denoiser together with early stopping.

Early stopping serves as a prominent form of implicit regularization across modern machine learning, ranging from gradient descent in reproducing kernel Hilbert spaces~\cite{RWY14,YRC07} to generative or untrained networks employed as reconstruction priors~\cite{JJ24,ICLR25}. Its role is especially transparent for ill-posed inverse problems~\cite{BMG26,H98,CRV02,EHN96}, where the stopping index dictates the effective level of regularization. Under the known noise level $\sigma$, the Landweber iteration~\cite{HNS95,KNS08} stopped by the discrepancy principle is the prototypical example for nonlinear inverse problems.

\subsection{Repeated measurements and unknown noise level}
Given the success of \texttt{DDIR}, a natural question is how to exploit measurements that can be repeated, so that independent observations of the same quantity become available. This setting arises whenever an experiment can be repeated, and averaging such data is a classical noise-reduction technique~\cite{HA10}. It has been studied in statistics~\cite{DMTZ15} and, more recently, in inverse problems: Harrach, Jahn and Potthast showed that averaging allows the discrepancy principle to be used without knowing the noise level or its distribution~\cite{HJB20,HJB23,TJ21}, and Jin and Wang analysed a dual gradient method with repeated data~\cite{JW23}. A related but different setting is that of sequential data, as in filtering and data assimilation~\cite{GE09,GE03,LSZ15}, for which sequential versions of the iteratively regularized Gauss--Newton method were developed in~\cite{CIL23,BCD25}. Stochastic convergence of regularization methods under random noise has also been analysed in~\cite{LZ26}.

When the noise level is unknown, one must otherwise resort to heuristic stopping rules that use only the noisy data, such as the Hanke--Raus rule~\cite{BG26,BMG24,EHN96,HR96, Jin16, Jin17,real24} or quasi-optimality criteria~\cite{BK08}. Heuristic rules typically require restrictive conditions on the noise to be well defined, and Bakushinskii's veto rules out worst-case convergence guarantees for them. The statistical discrepancy principle developed in this work avoids these issues: it is an a posteriori rule built from the repeated measurements, it does not need the noise level, and it comes with convergence guarantees.

\subsection{Related work and novelty}\label{ssec:novelty}
The contribution of this work consists of two parts, which are independent of each other.

\emph{(a) A weaker class of denoisers.} The analysis of \texttt{DDIR} in~\cite{BGJJ26} requires the denoiser to be differentiable with symmetric Jacobian, $q$-contractive on all of $U$ with $q<1$, and such that every solution of $\mathcal G(u)=v$ is a fixed point of $D$. Our analysis works directly with the residual $\Psi=I-D$ and uses only its monotonicity. By Lemma~\ref{lem:relaxed_denoiser}, monotonicity of $\Psi$ is equivalent to pseudo-contractivity of $D$ in the sense of Browder and Petryshyn~\cite{BP67},
$$
\|D(u)-D(\tilde u)\|^2 \le \|u-\tilde u\|^2 + p_c\|(I-D)(u)-(I-D)(\tilde u)\|^2, \qquad p_c\in[0,1].
$$
For $p_c=0$ this is non-expansiveness. For $p_c\in(0,1)$, the residual $\Psi$ is $\frac{1-p_c}{2}$-cocoercive, and for $p_c=1$ it is merely monotone. In both cases $D$ may be expansive in some directions. Wei, Chen and Li~\cite{WCL24} showed that pseudo-contractivity is weaker than non-expansiveness, averagedness and firm non-expansiveness, that it can be enforced when training deep denoisers, and that it improves denoising quality. Their results concern convergence of PnP iterations to a fixed point for a fixed noise level. To the best of our knowledge, the present paper gives the first convergent regularization theory with early stopping under this class of denoisers. Moreover, the analysis needs only that the limit of the exact-data iteration be a fixed point of $D$, and with summable denoiser weights not even that, see Theorem~\ref{thm:inexact_main}. This part of the analysis does not rely on repeated measurements.

\emph{(b) Repeated measurements without noise level.} Using averaged data and the sample variance, the iteration is stopped by a statistical discrepancy principle that requires only that the noise be unbiased with finite variance. We prove convergence in probability and in $L^p$ as the number $m$ of measurements grows. This is consistent with the observation of~\cite{HJB20} that a naive use of the discrepancy principle need not yield $L^2$ convergence: in our setting, $L^p$ convergence for all $p$ follows from a deterministic safeguard that is never active on the event on which the analysis takes place (Remark~\ref{rem:safeguard}).

A further difference with the classical theory concerns the tangential cone condition. The nonlinear Landweber iteration with the discrepancy principle is usually analysed under the tangential cone condition with constant $\kappa<1/2$~\cite{HNS95,KNS08}. Owing to the adaptive step size, our analysis only requires $\kappa<1$, at the price of a tolerance that must grow as $\kappa\to1$. Table~\ref{tab:literature}~\footnote{``Reg.'' indicates whether convergence is proved as the noise vanishes.} summarizes the comparison.

\begin{table}[t]
\centering\scriptsize\setlength{\tabcolsep}{3pt}
\caption{Comparison with related denoiser-based and repeated-measurement methods.}
\label{tab:literature}
\begin{tabular}{L{2.7cm}L{1.6cm}L{3.5cm}L{1.2cm}L{0.6cm}L{1.3cm}}\toprule
Work & Forward op. & Denoiser assumption & Noise level & Reg. & Repeated data \\ \midrule
RED~\cite{REM17}, RED-PRO~\cite{CEM21} & linear & differentiable, symmetric Jacobian / demicontractive & needed & \ding{56} & \ding{56} \\
Convergent PnP~\cite{RLWY19,HLP22,PRTW21,WCL24} & linear & Lipschitz-type, up to pseudo-contractive~\cite{WCL24} & -- & \ding{56} & \ding{56} \\
\cite{EH24,HMSS25} & linear & prox-type / linear spectral filter & needed & \ding{51} & \ding{56} \\
\cite{HJB20,HJB23,JW23} & linear & none (no denoiser) & not needed & \ding{51} & \ding{51} \\
\texttt{DDIR}~\cite{BGJJ26} & nonlinear, TCC & differentiable, symmetric Jacobian, $q$-contractive, all solutions in $\mathrm{Fix}(D)$ & needed & \ding{51} & \ding{56} \\
\textbf{This work} & nonlinear, TCC, $\kappa<1$ & pseudo-contractive and continuous & not needed & \ding{51} & \ding{51} \\
\bottomrule\end{tabular}
\end{table}

We stress what is not covered. We do not derive convergence rates. The limit of the method is the limit $\hat u$ of the exact-data iteration, which coincides with $u^\dagger$ only under a local uniqueness condition. Finally, the denoiser is not shown to select a particular solution (Remark~\ref{rem:strict_exact}).

\subsection{Contributions}
\begin{itemize}
\item We propose \texttt{SDIR}, a statistical denoiser-driven iterative regularization method for nonlinear inverse problems whose analysis needs only monotonicity of the residual $\Psi$, i.e.\ pseudo-contractivity of $D$, together with continuity. No differentiability, Jacobian symmetry or contractivity is needed.
\item For repeated measurements, \texttt{SDIR} is stopped by a statistical discrepancy principle that requires no knowledge of the noise level or of its distribution beyond finite variance.
\item For forward operators satisfying the tangential cone condition with $\kappa<1$, we prove monotonicity and finite termination on an event of probability tending to one, pathwise and mean-square stability, and convergence of the stopped iterate in probability and in $L^p$ for every $p\in(0,\infty)$ (Theorem~\ref{thm: non noisy}). With summable denoiser weights, the fixed-point property of the exact solution is not needed (Theorem~\ref{thm:inexact_main}).
\item Numerical experiments on image deblurring with a learned monotone-residual CNN, phaseless tomography and an eikonal travel-time problem illustrate the theory and compare \texttt{SDIR} with \texttt{DDIR}, Landweber, RED and PnP methods.
\end{itemize}
\bigskip
The analysis requires arguments that are not standard for denoiser-based regularization methods. Since a pseudo-contractive denoiser has, in general, no regularization potential (Remark~\ref{rem:no_potential}), \texttt{SDIR} is not a gradient method for any functional, and we work directly with the monotone residual $\Psi$ instead of a variational formulation. The descent estimate is proved with respect to every solution that is a fixed point of $D$, which is what allows convergence to the limit of the exact-data iteration when the solution is not unique. The length of the denoiser step is coupled to the squared residual, which makes the cumulative effect of the denoiser summable, and a cap on its weight keeps one iteration step continuous at fixed points of $D$, as needed for stability. Convergence in $L^p$ for every $p$ is obtained from a stopping safeguard that is provably inactive on the event on which the analysis takes place, together with a decomposition of the error according to the value of the random stopping index. Finally, a quasi-Fejér argument with summable denoiser weights replaces the fixed-point property of the exact solution. To the best of our knowledge, these ingredients have not been combined before in the analysis of denoiser-driven regularization.
 
\subsection{Outline}
The outline of this paper is as follows. 
Section~\ref{sec:alg} presents the observation model, the statistical discrepancy principle, the algorithm and the required  assumptions. Then Section~\ref{sec:theory} contains and presents our convergence analysis. Numerical experiments for image deblurring and phase retrieval CT are reported in Section~\ref{sec:numerics}, which verify the theory, and gains with our methodology. Section~\ref{sec:conc} concludes the paper by summarizing the main findings and outlining some potential directions for future research. A discussion of the assumptions with examples and non-examples, auxiliary results, a third experiment on an eikonal equation and further numerical results are collected in the appendices.

\section{Proposed method}
\label{sec:alg}
\noindent Throughout, $U$ and $V$ are real separable Hilbert spaces with inner product $\langle\cdot,\cdot\rangle$ and induced norm $\|\cdot\|$, and $\mathcal B_\wp(u):=\{\tilde u\in U:\ \|\tilde u-u\|\le\wp\}$ denotes the closed ball of radius $\wp$ around $u$.

\subsection{Repeated measurements}
To begin we now consider repeated measurements of the form
\begin{equation}
\label{eqn:dyn_model_eqn}
v_i = \mathcal{G}(u^\dagger) + \eta_i, \qquad i = 1,2,\dots,
\end{equation}
of the exact data $v:=\mathcal G(u^\dagger)$, where the $\eta_i$ are $V$-valued random variables on a probability space $(\Omega, \mathbb{F}, \mathbb{P})$. To continue we require an assumption on the noise.
\begin{assumption}
\label{assump:iid}
The measurements $\{v_i\}_{i \geq 1}$ are i.i.d.\ $V$-valued random variables, unbiased, $\mathbb{E}[v_1] = v$, and of finite, nonzero variance
$$
0 < \sigma^2 := \mathbb{E}\bigl[\|v_1 - v\|^2\bigr] < \infty.
$$
\end{assumption}
\noindent The averaged data with $m$ measurements are
\begin{equation}\label{eqn:aveg_data}
\bar v^m := \frac{1}{m}\sum_{i=1}^m v_i = v + \bar\eta^m, \qquad \bar\eta^m := \frac{1}{m}\sum_{i=1}^m \eta_i.
\end{equation}
Since the $\eta_i$ are independent and centred, $\mathbb E\left[\langle\eta_r,\eta_s\rangle\right]=0$ for $r\neq s$, therefore
\begin{equation}\label{eqn:eta_estimate}
\mathbb{E}\left[ \|\bar \eta^m\|^2 \right] = \frac{1}{m^2}\sum_{r,s=1}^m \mathbb{E}[\langle \eta_r, \eta_s \rangle] = \frac{1}{m^2}\sum_{r=1}^m{\mathbb{E}\left[\|\eta_r\|^2 \right]} =\frac{\sigma^2}{m}.
\end{equation}
Thus the noise in the averaged data decays like $\sigma/\sqrt m$. This decay is what drives convergence as more data are assimilated.
The discrepancy principle requires the size of $\|\bar\eta^m\|$, which cannot be evaluated since $v$ is unknown. By \eqref{eqn:eta_estimate}, it suffices to estimate $\sigma$, which is done by the sample variance of the data, following~\cite{BG26,HJB20,JW23},
\begin{equation}\label{eqn:z_m}
z_m^2:= \frac{1}{m-1} \sum_{i=1}^m \|v_i-\bar v^m\|^2 = \frac{1}{m-1} \sum_{i=1}^m \|\eta_i-\bar\eta^m\|^2 .
\end{equation}
The first expression is computable, and $\mathbb{E}[z_m^2] = \sigma^2$ under Assumption~\ref{assump:iid}. We therefore approximate $\|\bar\eta^m\|$ by $z_m/\sqrt m$.

\subsection{Assumptions on the forward operator and the denoiser}
We require the following assumptions for the subsequent analysis.
\begin{assumption}
\label{assum:existence of a solution}
\begin{enumerate}
\item [(A1)] There exists $\wp> 0$ such that $\mathcal{B}_{2\wp}(u_0) \subset \operatorname{dom}(\mathcal{G})$, and $\mathcal G(u)=v$ has a solution $u^\dagger$ with $\|u^\dagger-u_0\|<\wp$.
\item [(A2)]  \(\mathcal{G} : \operatorname{dom}(\mathcal G) \subseteq U \to V\) is continuous.
\item[(A3)] $\mathcal{G}$ is Fr\'echet differentiable on $\operatorname{dom}(\mathcal{G})$, the mapping
$u \mapsto \mathcal{G}'(u)$ is continuous on $\mathcal{B}_{2\wp}(u_0)$, and
\(
\|\mathcal{G}'(u)\| \le B_\mathcal{G}\)
for all \( u  \in \mathcal{B}_{2\wp}(u_0)
\)
and some constant $B_\mathcal{G} > 0$. Furthermore, there exists a constant
$0 \le \kappa < 1$ such that the tangential cone condition (TCC)
\begin{equation}\label{eqn:TCC}
\|\mathcal{G}(u) - \mathcal{G}(\tilde u) - \mathcal{G}'(\tilde u)(u - \tilde u)\|
\le \kappa \|\mathcal{G}(u) - \mathcal{G}(\tilde u)\|
\end{equation}
holds for all $u, \tilde u \in \mathcal{B}_{2\wp}(u_0)$.
\item[(A4)] There exists $R>2\wp$ with $\mathcal B_R(u_0)\subset\operatorname{dom}(\mathcal G)$, and the denoiser $D$ and the map $u\mapsto\mathcal G'(u)$ are Borel measurable on $\mathcal B_R(u_0)$.
\end{enumerate}
\end{assumption}

\noindent Assumption (A4) is used only for the results on stability and convergence in mean, Section~\ref{ssec:stability}. It fixes the radius $R$ of the safeguard in Algorithm~\ref{alg:DDIR} and guarantees that all iterates are random variables.

\begin{assumption}
\label{assump:denoiser}
The denoiser $D:U \to U$ satisfies the following
\begin{enumerate}
  \item[(D1)] $D$ is pseudo-contractive on $\mathcal B_{2\wp}(u_0)$, i.e., there exists a constant $p_c \in [0, 1]$ such that
$$
\|D(u)-D(\tilde u)\|^2 \le \|u -\tilde u\|^2 + p_c\|(I-D)(u)-(I-D)(\tilde u)\|^2
\quad \forall\, u, \tilde u\in \mathcal B_{2\wp}(u_0),
$$
\item[(D2)] the exact solution is a fixed point of the denoiser, $u^\dagger\in\mathrm{Fix}(D)$,
\item[(D3)] $D$ is continuous on $\mathcal B_{2\wp}(u_0)$.
\end{enumerate}
\end{assumption}
\noindent When $p_c \in [0, 1), D$ is called strictly pseudo-contractive. By Proposition~\ref{lem:Dk-delta-contract}, strict pseudo-contractivity implies (D3). We write $\Psi:=I-D$ for the residual of the denoiser, and introduce the solution sets
$$
\mathcal S := \{u\in\mathcal B_{2\wp}(u_0):\ \mathcal G(u)=v\},
\qquad
\mathcal S_D := \mathcal S\cap\mathrm{Fix}(D).
$$
By (A1) and (D2), $u^\dagger\in\mathcal S_D$.~\footnote{Appendix~\ref{ssec:assumptions} discusses each assumption, with examples and non-examples.}

\subsection{The iteration}
For a single noisy measurement $v^\sigma$ with known noise level, the \texttt{DDIR} method of~\cite{BGJJ26} is motivated by the RED-type problem
\begin{equation}\label{eqn:red_minimization}
u_\lambda^\sigma := \underset{u \in \mathrm{dom}(\mathcal{G})}{\arg\min} \left\{ \tfrac12\|\mathcal{G}(u)- v^\sigma\|^2 + \lambda \mathfrak{R}_{\mathrm{red}}(u) \right\},
\qquad \mathfrak{R}_{\mathrm{red}}(u) = \frac{1}{2} \langle u, u - D_\alpha(u) \rangle ,
\end{equation}
where $D_\alpha := \alpha D + (1-\alpha)I$, $\alpha \in (0, 1)$, is an averaged denoiser. Under differentiability and Jacobian symmetry of $D$, $\nabla\mathfrak R_{\mathrm{red}}(u)=u-D_\alpha(u)$, and gradient descent with adaptive step sizes gives
\begin{equation}\label{eqn:ddir}
u_{n+1}^\sigma = u_n^\sigma - \mu_n^\sigma \mathcal{G}'(u_n^\sigma)^*\big(\mathcal{G}(u_n^\sigma) - v^\sigma\big) - \lambda_n^\sigma\big(u_n^\sigma - D_{\alpha_n}(u_n^\sigma)\big), \qquad n=0,1,2,\dots,
\end{equation}
stopped by the discrepancy principle with the known noise level. The analysis in~\cite{BGJJ26} also assumes $q$-contractivity of $D$ with $q<1$ on $U$, see~\cite[Assumption 2.8]{BGJJ26}. We do not differentiate $\mathfrak R_{\mathrm{red}}$: our analysis works directly with the residual
\(
\Psi_\alpha:=I-D_\alpha=\alpha\,\Psi ,
\)
and uses only its monotonicity. The proposed \texttt{SDIR} iteration applied to the averaged data is
\begin{equation}\label{eq:dddir_iter}
u_{n+1}^m = u_n^m - \mu_n^m \mathcal{G}'(u_n^m)^*r_n^m - \lambda_n^m \Psi_{\alpha_n}(u_n^m), \; r_n^m:=\mathcal{G}(u_n^m) - \bar v^m,\; n=0,1,2,\dots,
\end{equation}
with $u_0^m:=u_0$, where $\{\alpha_n\}\subset(0,1)$ is a fixed, data-independent sequence controlling the strength of the denoiser. The step sizes are
\begin{align}
\mu_n^m &= \min\left\{ \frac{\gamma_0 \|r_n^m\|}{\|\mathcal{G}'(u_n^m)^*r_n^m\|},\ \gamma_1 \right\}, \label{eq:mu_seq}\\
\lambda_n^m &= \min\left\{ \frac{\nu_0 \|r_n^m\|^2}{\|\Psi_{\alpha_n}(u_n^m)\|},\ \frac{\nu_1}{\|\Psi_{\alpha_n}(u_n^m)\|},\ \nu_2 \right\}, \label{eq:lambda_seq}
\end{align}
with the conventions $\mu_n^m:=\gamma_1$ if $\mathcal G'(u_n^m)^*r_n^m=0$ and $\lambda_n^m:=0$ if $\Psi_{\alpha_n}(u_n^m)=0$. Here $\gamma_0,\gamma_1,\nu_0,\nu_1,\nu_2>0$ are fixed constants, and we set $\gamma:=\min\{\gamma_0/B_{\mathcal G},\gamma_1\}$.
\begin{remark}\label{rem:no_potential}
Cyclically firmly nonexpansive denoisers designed by Rockafellar-type regularizers used in~\cite{CEM21}, e.g.\ proximal maps, are pseudo-contractive, but the converse fails. A pseudo-contractive denoiser has a monotone residual, and a monotone operator need not be cyclically monotone. For the linear map $D=I+S$ with $S\neq0$ skew-symmetric (Remark~\ref{rem:ass_D1}), $\Psi=-S$ is monotone, but $\Psi$ is not the (sub)gradient of any function, since a linear (sub)gradient field must be symmetric. Hence, for the class of denoisers considered here, a Rockafellar potential $\mathfrak R_\Psi$ does not exist in general, and \texttt{SDIR} is not a gradient method for a variational functional. This is why our analysis works directly with the monotonicity of $\Psi$. The variational interpretation is available for the TV proximal maps used in Section~\ref{sec:numerics}, but not for the learned denoiser.
\end{remark}
The following lemma provides important properites on the step sizes.
\begin{lem}\label{lem:stepsizes}
For every $n$, the step sizes \eqref{eq:mu_seq}--\eqref{eq:lambda_seq} satisfy
\begin{align}
 &\big\|\mu_n^m\,\mathcal G'(u_n^m)^*r_n^m\big\| \le \gamma_0\,\|r_n^m\|, \quad\text{and}\quad \mu_n^m \ge \gamma \ \text{ if } u_n^m\in\mathcal B_{2\wp}(u_0), \label{S1}\tag{S1}\\
 &\big\|\lambda_n^m\,\Psi_{\alpha_n}(u_n^m)\big\|^2 \le \nu_0\nu_1\,\|r_n^m\|^2, \label{S2}\tag{S2}\\
 &\big\|\lambda_n^m\,\Psi_{\alpha_n}(u_n^m)\big\| \le \nu_0\,\|r_n^m\|^2, \label{S3}\tag{S3}\\
 &0\le\lambda_n^m\le\nu_2. \label{S4}\tag{S4}
\end{align}
\end{lem}
\begin{proof}
If $\mathcal G'(u_n^m)^*r_n^m\neq0$, then $\|\mu_n^m\mathcal G'(u_n^m)^*r_n^m\|\le\gamma_0\|r_n^m\|$ by the first entry of \eqref{eq:mu_seq}; otherwise the left-hand side vanishes. If $u_n^m\in\mathcal B_{2\wp}(u_0)$, then $\|\mathcal G'(u_n^m)^*r_n^m\|\le B_{\mathcal G}\|r_n^m\|$ by (A3), so the first entry of \eqref{eq:mu_seq} is at least $\gamma_0/B_{\mathcal G}$ and $\mu_n^m\ge\gamma$. If $\Psi_{\alpha_n}(u_n^m)=0$, then (S2)--(S4) are trivial. Otherwise $$\|\lambda_n^m\Psi_{\alpha_n}(u_n^m)\|\le\min\{\nu_0\|r_n^m\|^2,\nu_1\}$$ which gives (S3), and (S2) follows from $\min\{a,b\}^2\le ab$ for $a,b\ge0$. Finally, (S4) is the third entry of \eqref{eq:lambda_seq}.
\end{proof}

\noindent All results below use the step sizes only through (S1)--(S4). Any other step-size rule with these properties may be used instead.

\begin{remark}\label{rem:alpha_role}
Since $\Psi_\alpha=\alpha\Psi$, the denoiser step can be written as
\[
\lambda_n^m\Psi_{\alpha_n}(u_n^m)=\min\big\{\nu_0\|r_n^m\|^2,\ \nu_1,\ \nu_2\,\alpha_n\|\Psi(u_n^m)\|\big\}\,\frac{\Psi(u_n^m)}{\|\Psi(u_n^m)\|}.
\]
Its direction is that of $\Psi(u_n^m)$, its length is at most $\min\{\nu_0\|r_n^m\|^2,\nu_1\}$, and the parameter $\alpha_n$ enters only through the cap $\nu_2$. Without the cap, $\alpha_n$ would have no effect at all. The cap is needed for the continuity of one iteration step at fixed points of $D$, Lemma~\ref{lem:one_step}. Moreover, $\alpha_n\to0$ shrinks the denoiser step in late iterations, and a summable sequence $\{\alpha_n\}$ removes the need for (D2), see Section~\ref{ssec:inexact}.
\end{remark}

\subsection{Statistical discrepancy principle and algorithm}
Since the iterates are computed from random data, the stopping index is a random variable.
\begin{defn}
\label{def:sdp}
Let $\tau_m>1$, let $N_{\max}(m) \in \mathbb{N}$ be an iteration budget, and let $R$ be as in (A4). The stopping index $n_{\mathrm{dp}}$ is the smallest $n\in\{0,1,\dots,N_{\max}(m)\}$ such that
\begin{equation}\label{eq:seq_dp}
\|\mathcal{G}(u_n^m) - \bar v^m\| \le \frac{\tau_m}{\sqrt{m}}\,z_m
\qquad\text{or}\qquad
n<N_{\max}(m)\ \text{ and }\ \|u_{n+1}^m-u_0\|\ge R ,
\end{equation}
with $n_{\mathrm{dp}}:=N_{\max}(m)$ if no such $n$ exists.
\end{defn}
\noindent By induction, all iterates $u_0^m,\dots,u_{n_{\mathrm{dp}}}^m$ lie in $\mathcal B_R(u_0)\subset\operatorname{dom}(\mathcal G)$, so they are well defined, and $0 \le n_{\mathrm{dp}} \le N_{\max}(m)$ pointwise on $\Omega$. The second condition in \eqref{eq:seq_dp} is a safeguard. We show below that it is never active on the event on which the analysis takes place, and that it is asymptotically inactive along almost every sequence of data. Its only purpose is to keep the output bounded, which yields convergence in $L^p$ for every $p$.
Following~\cite{JW23}, the analysis is carried out on the event
\begin{equation}\label{eqn:event}
\mathcal E_m:= \left\{ |z_m - \sigma| \leq \frac{\sigma}{2}\right\}\cap\left\{ \|\bar \eta^m\| \leq \frac{\tau_m}{\vartheta\sqrt{m}}\,z_m \right\},
\qquad\text{where}\quad \vartheta> \frac{1+ \kappa}{1-\kappa}.
\end{equation}
On $\mathcal E_m$, the noise is controlled by the computable quantity $z_m$. We impose the following conditions on the tolerance $\tau_m$ and the budget
\begin{equation}\label{eqn:tau_assum}
\text{(T1)}\ \ \tau_m\to\infty, \qquad
\text{(T2)}\ \ \tau_m/\sqrt m\to0, \qquad
\text{(T3)}\ \ N_{\max}(m)\to\infty \;\text{as } m\to\infty .
\end{equation}
For instance, $\tau_m=\tau_0\log(m+1)$ or $\tau_m=\tau_0 m^{1/4}$ with $\tau_0>0$, together with $N_{\max}(m)=m$, satisfy \eqref{eqn:tau_assum}. Under Assumption~\ref{assump:iid} and (T1),
\begin{equation}\label{eq:Gamma_c_bound}
  \mathbb P(\mathcal E_m^c) \le \mathbb P\Big(|z_m^2-\sigma^2|>\tfrac{\sigma^2}{2}\Big)
  + \frac{4\vartheta^2}{\tau_m^2}\ \to\ 0 \qquad\text{as } m\to\infty ,
\end{equation}
see Lemma~\ref{lem:prob_event}. The complete method is summarized in Algorithm~\ref{alg:DDIR}.

\begin{algorithm}[h!]
\caption{\texttt{SDIR} with statistical early stopping}
\label{alg:DDIR}
\begin{algorithmic}
\STATE{\textbf{Given:} $\mathcal{G}$, $D$, measurements $v_1, \ldots, v_m$, $u_0$,  $\tau_m$, $N_{\max}(m)$, and $R$.}
\STATE{\textbf{Parameters:} $\gamma_0, \gamma_1, \nu_0, \nu_1,\nu_2>0$ and $\{\alpha_n\}\subset(0,1)$.}
\STATE{Set $\bar v^m := \frac{1}{m}\sum_{i=1}^m v_i$, \ $z_m := \Big(\frac{1}{m-1}\sum_{i=1}^{m}\|v_i - \bar v^m\|^2\Big)^{1/2}$, \ $u_0^m := u_0$, \ $n := 0$.}
\WHILE{$\|\mathcal{G}(u_n^m) - \bar v^m\| > \tau_m z_m/\sqrt{m}$ \textbf{and} $n<N_{\max}(m)$}
    \STATE{Compute $\Psi_{\alpha_n}(u_n^m) = \alpha_n\big(u_n^m-D(u_n^m)\big)$ and the step sizes $\mu_n^m$, $\lambda_n^m$ from \eqref{eq:mu_seq}--\eqref{eq:lambda_seq}.}
    \STATE{Compute $w_n^m := u_n^m - \mu_n^m \mathcal{G}'(u_n^m)^*(\mathcal G(u_n^m) - \bar v^m) - \lambda_n^m \Psi_{\alpha_n}(u_n^m)$.}
    \IF{$\|w-u_0\|\ge R$}
       \STATE{\textbf{break} \quad (safeguard)}
    \ENDIF
    \STATE{Set $u_{n+1}^m := w_n^m$ and $n \leftarrow n+1$.}
\ENDWHILE
\RETURN{$u_{n_{\mathrm{dp}}}^m:=u_n^m$.}
\end{algorithmic}
\end{algorithm}

\section{Convergence analysis}\label{sec:theory}
In this section, we establish the regularization properties of the proposed method. We first show monotonicity of the iterates and finite termination (Section~\ref{ssec:monotone}), then convergence for exact data (Section~\ref{ssec:exact}), stability with respect to the data and the main convergence result (Section~\ref{ssec:stability}), and finally an extension in which the fixed-point property (D2) is dropped (Section~\ref{ssec:inexact}).
Throughout, $u_n^m$ denotes the iterates of the recursion \eqref{eq:dddir_iter}, as long as they are defined, and
\begin{align*}
n_*^m &:= \inf\Big\{n\ge0:\ \|\mathcal G(u_n^m)-\bar v^m\|\le\frac{\tau_m}{\sqrt m}z_m\Big\}
\in\mathbb N_0\cup\{\infty\}, \\
\bar n^m&:=\min\{n_*^m,N_{\max}(m)\},
\end{align*}
denote the discrepancy index of the iteration run without budget and safeguard, and its truncation by the budget.

\subsection{Monotonicity and finite termination}\label{ssec:monotone}
The following lemma shows that the residual of a pseudo-contractive denoiser is monotone. This is the only property of the denoiser used in this subsection.
\begin{lem}\label{lem:relaxed_denoiser}
Let (D1) of Assumption~\ref{assump:denoiser} hold with constant $p_c\in[0,1]$, and let
$\alpha\in(0,1)$. Then $\Psi_\alpha := I-D_\alpha=\alpha\Psi$ and, for all
$u,\tilde u\in\mathcal B_{2\wp}(u_0)$,
\begin{equation}\label{eq:Psi_monotone}
  \big\langle \Psi_\alpha(u)-\Psi_\alpha(\tilde u),\,u-\tilde u\big\rangle
  \;\ge\; \frac{1-p_c}{2\alpha}\,\big\|\Psi_\alpha(u)-\Psi_\alpha(\tilde u)\big\|^2
  \;\ge\; 0 .
\end{equation}
In particular, $\Psi_\alpha$ is monotone on $\mathcal B_{2\wp}(u_0)$, and if $p_c<1$ it is
$\frac{1-p_c}{2\alpha}$-cocoercive there. Conversely, \eqref{eq:Psi_monotone} with $\alpha=1$ implies (D1). Under (D2), $\Psi_\alpha(u^\dagger)=0$.
\end{lem}

\begin{proof}
Since $D_\alpha=\alpha D+(1-\alpha)I$, we have $\Psi_\alpha=\alpha(I-D)=\alpha\Psi$, and (D2) gives $\Psi_\alpha(u^\dagger)=0$.
For $u,\tilde u \in \mathcal B_{2\wp}(u_0)$, we have $D(u)-D(\tilde u)=(u-\tilde u)-(\Psi(u)-\Psi(\tilde u))$, and hence
\[
\|D(u)-D(\tilde u)\|^2
= \|u-\tilde u\|^2 - 2\langle \Psi(u)-\Psi(\tilde u),\,u-\tilde u\rangle + \|\Psi(u)-\Psi(\tilde u)\|^2 .
\]
Therefore (D1) is equivalent to
\(
  \langle \Psi(u)-\Psi(\tilde u),\,u-\tilde u\rangle \ge \frac{1-p_c}{2}\,\|\Psi(u)-\Psi(\tilde u)\|^2 .
\)
Multiplying the last inequality by $\alpha>0$ and using
$\|\Psi(u)-\Psi(\tilde u)\|^2=\alpha^{-2}\|\Psi_\alpha(u)-\Psi_\alpha(\tilde u)\|^2$ yields \eqref{eq:Psi_monotone}. The right-hand side is non-negative because $p_c\le1$.
\end{proof}

\noindent The next lemma is the core of the analysis. It is stated for every point of $\mathcal S_D$, since the main theorem requires monotonicity with respect to the limit of exact-data iteration.
\begin{lem}\label{lem:dDDIR_monotonicity}
Suppose that (A1)--(A3) of Assumption~\ref{assum:existence of a solution} and (D1)--(D2) of Assumption~\ref{assump:denoiser} hold, that the step sizes satisfy (S1)--(S2), and that
\begin{equation}\label{eq:C_DDIR}
  \mathcal C_D := \Big(1-\kappa-\tfrac{1+\kappa}{\vartheta}\Big)\gamma - \gamma_0^2 - \nu_0\nu_1 > 0 .
\end{equation}
Then, on the event $\mathcal E_m$, the following holds for every integer $0\le j<\bar n^m$:
\begin{enumerate}
  \item[(i)] \textbf{Invariance:} $u_j^m,u_{j+1}^m\in\mathcal B_\wp(u^\dagger)$, and $\|u_{j+1}^m-u_0\|<2\wp$.
  \item[(ii)] \textbf{Monotonicity:} for every $\bar u\in\mathcal S_D$,
  \begin{equation}\label{eq:descent_DDIR}
  \|u_{j+1}^m-\bar u\|^2\le\|u_j^m-\bar u\|^2-2\,\mathcal C_D\,\|r_j^m\|^2 .
  \end{equation}
  \item[(iii)] \textbf{Residual control:} $\displaystyle \sum_{i=0}^{j}\|r_i^m\|^2 \le \frac{1}{2\,\mathcal C_D}\,\|u_0-u^\dagger\|^2$.
\end{enumerate}
Moreover, the safeguard in \eqref{eq:seq_dp} is not active on $\mathcal E_m$, i.e.\ $n_{\mathrm{dp}}=\bar n^m$ on $\mathcal E_m$.
\end{lem}

\begin{proof}
We argue by induction on $j$. By (A1), $\|u_0^m-u^\dagger\|=\|u_0-u^\dagger\|<\wp$. Let $0\le j<\bar n^m$ and suppose that $u_j^m\in\mathcal B_\wp(u^\dagger)$. Then
$\|u_j^m-u_0\|\le\|u_j^m-u^\dagger\|+\|u^\dagger-u_0\|\le 2\wp$. Fix $\bar u\in\mathcal S_D$, which lies in $\mathcal B_{2\wp}(u_0)$ by definition. Set
$$ g_j := u_j^m - \bar u, \qquad
  h_j := \mu_j^m\,\mathcal G'(u_j^m)^*r_j^m + \lambda_j^m\,\Psi_{\alpha_j}(u_j^m),
$$
so that $g_{j+1}=g_j-h_j$ and
\begin{equation}\label{eq:split_DDIR}
  \|g_{j+1}\|^2-\|g_j\|^2 = \|h_j\|^2 - 2\langle g_j,h_j\rangle .
\end{equation}
By $(a_1+a_2)^2\le 2a_1^2+2a_2^2$ together with (S1) and (S2),
\begin{equation}\label{eq:h_DDIR}
  \|h_j\|^2 \le 2(\gamma_0^2+\nu_0\nu_1)\|r_j^m\|^2 .
\end{equation}
We split $-\langle g_j,h_j\rangle=-\mathrm{I}-\mathrm{II}$ with $\mathrm I:=\mu_j^m\langle g_j,\mathcal G'(u_j^m)^*r_j^m\rangle$ and $\mathrm{II}:=\lambda_j^m\langle g_j,\Psi_{\alpha_j}(u_j^m)\rangle$. To compute I, note that  $\mathcal G(\bar u)=v$ and $\bar v^m=v+\bar\eta^m$, which gives
$$
 r_j^m - \mathcal G'(u_j^m)(u_j^m-\bar u)
 = \big[\mathcal G(u_j^m)-\mathcal G(\bar u)-\mathcal G'(u_j^m)(u_j^m-\bar u)\big] - \bar\eta^m .
$$
The TCC \eqref{eqn:TCC} for the pair $(\bar u,u_j^m)$ and $\mathcal G(u_j^m)-\mathcal G(\bar u)=r_j^m+\bar\eta^m$ give
$$
\big\|r_j^m - \mathcal G'(u_j^m)(u_j^m-\bar u)\big\|
\le \kappa\|r_j^m+\bar\eta^m\| + \|\bar\eta^m\| \le \kappa\|r_j^m\| + (1+\kappa)\|\bar\eta^m\|.
$$
Hence
\begin{align*}
-\mathrm I
 &= \mu_j^m\big\langle r_j^m-\mathcal G'(u_j^m)(u_j^m-\bar u),\,r_j^m\big\rangle - \mu_j^m\|r_j^m\|^2
 \\& \le -(1-\kappa)\mu_j^m\|r_j^m\|^2 + (1+\kappa)\mu_j^m\|\bar\eta^m\|\,\|r_j^m\| .
\end{align*}

Since $j<n_*^m$, we have $\|r_j^m\|>\tau_m z_m/\sqrt m$, and on $\mathcal E_m$ therefore
$\|\bar \eta^m\|\le\tau_m z_m/(\vartheta \sqrt m)<\|r_j^m\|/\vartheta$. The bracket $1-\kappa-(1+\kappa)/\vartheta$ is positive by the choice of $\vartheta$ in \eqref{eqn:event}, and $\mu_j^m\ge\gamma$ by (S1) since $u_j^m\in\mathcal B_{2\wp}(u_0)$. Thus
\begin{equation}\label{g_j with r_j}
 -\mathrm I
 \le -\Big(1-\kappa-\tfrac{1+\kappa}{\vartheta}\Big)\gamma\,\|r_j^m\|^2 .
\end{equation}
Next, we compute term II. Since $\bar u\in\mathrm{Fix}(D)$, we have $\Psi_{\alpha_j}(\bar u)=0$, and Lemma~\ref{lem:relaxed_denoiser} gives
\begin{equation}\label{g_j with psi_j}
 -\mathrm{II}
 = -\lambda_j^m\big\langle u_j^m-\bar u,\;\Psi_{\alpha_j}(u_j^m)-\Psi_{\alpha_j}(\bar u)\big\rangle
 \le 0 .
\end{equation}

Inserting \eqref{eq:h_DDIR}, \eqref{g_j with r_j} and \eqref{g_j with psi_j} into \eqref{eq:split_DDIR} yields \eqref{eq:descent_DDIR}. For $\bar u=u^\dagger$, it gives $\|u_{j+1}^m-u^\dagger\|\le\|u_j^m-u^\dagger\|\le\|u_0-u^\dagger\|<\wp$, which completes the induction and proves (i) and (ii). The bound $\|u_{j+1}^m-u_0\|<2\wp$ follows from the triangle inequality. Summing \eqref{eq:descent_DDIR} with $\bar u=u^\dagger$ over $i=0,\dots,j$ gives (iii).

Finally, for $n<\bar n^m$ the discrepancy criterion fails, and by (i), $\|u^m_{n+1}-u_0\|<2\wp<R$, so the safeguard condition fails as well. Hence $n_{\mathrm{dp}}\ge\bar n^m$ and, at $n=\bar n^m$, either the discrepancy criterion holds or $n=N_{\max}(m)$, so $n_{\mathrm{dp}}=\bar n^m$.
\end{proof}

\begin{thm}\label{thm:dDDIR_termination}
Let the assumptions of Lemma~\ref{lem:dDDIR_monotonicity} hold. Then, on $\mathcal E_m$,
\begin{equation}\label{eq:n_star_bound}
  n_*^m < \frac{2m\,\|u_0-u^\dagger\|^2}{\mathcal C_D\,\tau_m^2\,\sigma^2}
  \le \frac{2m\,\wp^2}{\mathcal C_D\,\tau_m^2\,\sigma^2}.
\end{equation}
If, in addition, $N_{\max}(m)\ge2m\wp^2/(\mathcal C_D\tau_m^2\sigma^2)$, which holds for all large $m$ if (T1) holds and $N_{\max}(m)\ge m$, then on $\mathcal E_m$ we have $n_{\mathrm{dp}}=n_*^m<N_{\max}(m)$ and
\begin{equation}\label{eq:residual_at_stop}
  \|\mathcal G(u^m_{n_{\mathrm{dp}}})-\bar v^m\|
  \le\frac{\tau_m}{\sqrt m}\,z_m
  \le\frac{3\sigma}{2}\,\frac{\tau_m}{\sqrt m}.
\end{equation}
\end{thm}

\begin{proof}
The proof of Lemma~\ref{lem:dDDIR_monotonicity} uses the budget only through the definition of $\bar n^m$. It therefore applies verbatim to all $j<n_*^m$ (with $N_{\max}(m)=\infty$). Let $n\ge1$ be a finite integer with $n\le n_*^m$. (If $n_*^m=0$ there is nothing to prove.) Then
$\|r_j^m\|>\tau_m z_m/\sqrt m$ for $0\le j<n$, and Lemma~\ref{lem:dDDIR_monotonicity}(iii) together with $z_m\ge\sigma/2$ on $\mathcal E_m$ gives
$$
n\,\frac{\tau_m^2\sigma^2}{4m}\le n\,\frac{\tau_m^2z_m^2}{m}
 <\sum_{j=0}^{n-1}\|r_j^m\|^2
\le\frac{1}{2\,\mathcal C_D}\|u_0-u^\dagger\|^2 .
$$
The right-hand side is independent of $n$, so $n_*^m<\infty$, and taking $n=n_*^m$ yields \eqref{eq:n_star_bound}.  Under the additional condition on the budget, \eqref{eq:n_star_bound} gives $n_*^m<N_{\max}(m)$, so $\bar n^m=n_*^m$, and $n_{\mathrm{dp}}=n_*^m$ by Lemma~\ref{lem:dDDIR_monotonicity}. The discrepancy criterion holds at $n_{\mathrm{dp}}$, and $z_m\le3\sigma/2$ on $\mathcal E_m$.
\end{proof}

\begin{remark}[Strictly pseudo-contractive denoisers]\label{rem:strict_noisy}
Suppose $D$ is strictly \\ pseudo-contractive with $p_c\in[0,1)$. Bound $\|h_j\|^2\le 2\gamma_0^2\|r_j^m\|^2+2(\lambda_j^m)^2\|\Psi_{\alpha_j}(u_j^m)\|^2$ instead of \eqref{eq:h_DDIR}, and use the cocoercivity in \eqref{eq:Psi_monotone} in place of \eqref{g_j with psi_j}. The contributions of the denoiser to \eqref{eq:split_DDIR} then add up to
\[
\lambda_j^m\|\Psi_{\alpha_j}(u_j^m)\|^2\Big(2\lambda_j^m-\frac{1-p_c}{\alpha_j}\Big)\le 0
\qquad\text{whenever}\qquad \lambda_j^m\le\frac{1-p_c}{2\alpha_j}.
\]
By (S4), this holds for all $j$ if $\{\alpha_n\}$ is nonincreasing and $\nu_2\le(1-p_c)/(2\alpha_0)$. In this case, (S2) is not needed, and \eqref{eq:C_DDIR} can be replaced by the weaker condition
$\big(1-\kappa-\frac{1+\kappa}{\vartheta}\big)\gamma-\gamma_0^2>0$.
\end{remark}

\subsection{Convergence for exact data}\label{ssec:exact}
We now consider the iteration with exact data $v$,
\begin{equation}\label{eq:exact_iter}
u_{n+1} = u_n - \mu_n\mathcal G'(u_n)^*r_n - \lambda_n\Psi_{\alpha_n}(u_n),\qquad r_n:=\mathcal G(u_n)-v,\qquad n\ge0,
\end{equation}
with $u_0$ as before, the same sequence $\{\alpha_n\}$, and step sizes given by \eqref{eq:mu_seq}--\eqref{eq:lambda_seq} with $\bar v^m$ replaced by $v$, see Algorithm~\ref{alg:exactdata} below. 

\begin{algorithm}[h!]
\caption{\texttt{SDIR} with exact data}
\label{alg:exactdata}
\begin{algorithmic}
\STATE{\textbf{Given:} $\mathcal{G}$, $v$, $D$, $u_0$, and the parameters of Algorithm~\ref{alg:DDIR}.}
\FOR{$n=0,1,2,\dots$}
    \STATE{Compute $\Psi_{\alpha_n}(u_n)$, and $\mu_n$, $\lambda_n$ from \eqref{eq:mu_seq}--\eqref{eq:lambda_seq} with $\bar v^m$ replaced by $v$.}
    \STATE{Set $u_{n+1}=u_n-\mu_n \mathcal{G}'(u_n)^*(\mathcal{G}(u_n)-v)-\lambda_n \Psi_{\alpha_n}(u_n)$.}
\ENDFOR
\end{algorithmic}
\end{algorithm}

\begin{lem}\label{lemma: monotonicity for exact data}
Suppose that (A1)--(A3) and (D1)--(D2) hold, that the step sizes satisfy (S1)--(S2), and that
\[
  \mathcal C_0 := (1-\kappa)\gamma - \gamma_0^2 - \nu_0\nu_1 > 0 .
\]
Let $\{u_n\}_{n\ge0}$ be the iterates of Algorithm~\ref{alg:exactdata}, and set $r_n := \mathcal G(u_n)-v$. Then $\|u_n-u^\dagger\|\le\|u_0-u^\dagger\|<\wp$ and $\|u_n-u_0\|<2\wp$ for all $n\ge0$, and for every $\bar u\in\mathcal S_D$,
\begin{equation}\label{eq:descent_exact}
  \|u_{n+1}-\bar u\|^2-\|u_n-\bar u\|^2 \le -2\,\mathcal C_0\,\|r_n\|^2 \qquad \text{for all } n\ge0.
\end{equation}
In particular,
\begin{equation}\label{sum for non noisy case}
  \sum_{n=0}^{\infty}\|r_n\|^2 \le \frac{1}{2\,\mathcal C_0}\,\|u_0-u^\dagger\|^2 < \infty .
\end{equation}
If $D$ is strictly pseudo-contractive with $p_c\in[0,1)$ and $\lambda_n\le\frac{1-p_c}{2\alpha_n}$ for all $n$, the conclusions remain valid under (S1) alone, with $\mathcal C_0$ replaced by $\widetilde{\mathcal C}_0 := (1-\kappa)\gamma - \gamma_0^2>0$.
\end{lem}
\begin{proof}
Repeat the proof of Lemma~\ref{lem:dDDIR_monotonicity} with $\bar\eta^m=0$. Term~I is then bounded by $-(1-\kappa)\mu_n\|r_n\|^2\le-(1-\kappa)\gamma\|r_n\|^2$ without any condition on the residual, so the discrepancy condition is not needed and the estimates hold for every $n$. The last assertion follows as in Remark~\ref{rem:strict_noisy}.
\end{proof}
\noindent By \eqref{sum for non noisy case}, $\|r_n\|\to0$. Since $\mathcal C_0>\mathcal C_D$, condition \eqref{eq:C_DDIR} implies $\mathcal C_0>0$.

\begin{thm}\label{Convergence for exact data}
Suppose the conditions of Lemma~\ref{lemma: monotonicity for exact data} hold, and that the step sizes satisfy (S3). Then the iterates of Algorithm~\ref{alg:exactdata}
converge to a solution $\hat u$ of $\mathcal G(u)=v$ with
$\|\hat u-u^\dagger\|\le\|u_0-u^\dagger\|<\wp$, in particular $\hat u\in\mathcal S$.
If, in addition, $u^\dagger$ is the only solution of $\mathcal G(u)=v$ in
$\mathcal B_\wp(u^\dagger)$, then $\hat u=u^\dagger$.
\end{thm}

\noindent The proof is given in Appendix~\ref{sec:proofs}.

\begin{remark}
\label{rem:strict_exact}
Suppose $D$ is strictly pseudo-contractive with $p_c\in[0,1)$, (D2) holds, $\widetilde{\mathcal C}_0>0$ and $\lambda_j\le\frac{1-p_c}{4\alpha_j}$ for all $j$.
\begin{enumerate}
\item[(a)] The denoiser residuals are summable in the weighted sense
$$
\sum_{j=0}^{\infty}\lambda_j\alpha_j\,\|u_j-D(u_j)\|^2
\le \frac{2}{1-p_c}\,\|u_0-u^\dagger\|^2 .
$$
Indeed, with $\lambda_j\le\frac{1-p_c}{4\alpha_j}$ the denoiser contributions in Remark~\ref{rem:strict_noisy} are at most
$$
-\frac{1-p_c}{2\alpha_j}\lambda_j\|\Psi_{\alpha_j}(u_j)\|^2=-\frac{1-p_c}{2}\lambda_j\alpha_j\|\Psi(u_j)\|^2 ,
$$
and the claim follows by telescoping.
\item[(b)] By Proposition~\ref{lem:Dk-delta-contract}, $\Psi$ and $D$ are Lipschitz continuous with constants $\frac{2}{1-p_c}$ and $1+\frac{2}{1-p_c}$.
\end{enumerate}
One might hope that (a) forces the limit $\hat u$ to be a fixed point of $D$, so that the denoiser selects a solution. This is not the case in general: by (S3), $\lambda_j\alpha_j\|\Psi(u_j)\|\le\nu_0\|r_j\|^2$ is summable, so $\sum_j\lambda_j\alpha_j=\infty$ can only hold if $\liminf_j\|\Psi(u_j)\|=0$ already. The coupling of the denoiser weight to the residual is what makes the method a regularization method, but it also means that the denoiser acts as a stabilizer of the iteration rather than as a selection criterion among the solutions. Accordingly, Theorem~\ref{thm: non noisy} assumes $\hat u\in\mathrm{Fix}(D)$, and Theorem~\ref{thm:inexact_main} shows that this assumption can be dropped when $\sum_n\alpha_n<\infty$.
\end{remark}

\subsection{Stability and convergence for noisy data}\label{ssec:stability}

To establish the stability of Algorithm~\ref{alg:DDIR} with respect to its exact-data
counterpart Algorithm~\ref{alg:exactdata}, we show that, for every fixed iteration index,
the iterates computed from $m$ measurements converge to the corresponding exact-data
iterates as $m\to\infty$.
For $\alpha\in(0,1)$, $u\in\operatorname{dom}(\mathcal G)$ and data
$w\in V$, we write the step sizes \eqref{eq:mu_seq} and \eqref{eq:lambda_seq} as
\begin{equation}\label{eq:stepsizes_explicit}
\begin{aligned}
 \mu(u,w) &:= \min\Big\{\frac{\gamma_0\|\mathcal G(u)-w\|}
                     {\|\mathcal G'(u)^*(\mathcal G(u)-w)\|},\,\gamma_1\Big\}, \\
 \lambda_\alpha(u,w) &:= \min\Big\{\frac{\nu_0\|\mathcal G(u)-w\|^2}
                     {\|\Psi_\alpha(u)\|},\,\frac{\nu_1}{\|\Psi_\alpha(u)\|},\,\nu_2\Big\},
\end{aligned}
\end{equation}
with $\mu(u,w):=\gamma_1$ if $\mathcal G'(u)^*(\mathcal G(u)-w)=0$, and
$\lambda_\alpha(u,w):=0$ if $\Psi_\alpha(u)=0$. One step of the iteration with data $w$ is given by
\begin{equation}\label{eq:one_step_map}
 \Phi_\alpha(u,w) := u - \mu(u,w)\,\mathcal G'(u)^*\big(\mathcal G(u)-w\big)
                       - \lambda_\alpha(u,w)\,\Psi_\alpha(u),
\end{equation}
and we define recursively
\begin{equation}\label{eq:fn_map}
  f_0(w):=u_0,\qquad f_{n+1}(w):=\Phi_{\alpha_n}\big(f_n(w),w\big),\qquad n\ge0,
\end{equation}
whenever the right-hand side is well defined. Then $u_n=f_n(v)$ are the iterates of
Algorithm~\ref{alg:exactdata}, and $u_n^m=f_n(\bar v^m)$ are the iterates of the recursion \eqref{eq:dddir_iter}. To account for the safeguard, let
\[
n_R^m:=\min\big\{n\ge0:\ \|u_{n+1}^m-u_0\|\ge R\big\}\in\mathbb N_0\cup\{\infty\},\qquad
\tilde u_j^m:=u^m_{\min\{j,n_R^m\}},\quad j\ge0 .
\]
The sequence $\{\tilde u_j^m\}_{j\ge0}$ is the iteration continued beyond the stopping index and frozen once the safeguard would be triggered. It is well defined, $\|\tilde u_j^m-u_0\|<R$ for all $j$, and, by Definition~\ref{def:sdp}, $n_{\mathrm{dp}}\le n_R^m$, so that the output of Algorithm~\ref{alg:DDIR} is $u^m_{n_{\mathrm{dp}}}=\tilde u^m_{n_{\mathrm{dp}}}$. By (A2) and (A4), every $\tilde u_j^m$ is a $U$-valued random variable.

We now present a lemma discussing the continuity of a one-iteration step.
\begin{lem}
\label{lem:one_step}
Suppose that (A1)--(A3) and (D1)--(D3) hold, and let $\alpha\in(0,1)$. If $u\in\mathcal B_{2\wp}(u_0)$,
$\{u_l\}\subset\mathcal B_{2\wp}(u_0)$ with $u_l\to u$, and $w_l\to v$ as $l\to\infty$,
then
\[
  \lim_{l\to\infty}\Phi_\alpha(u_l,w_l)=\Phi_\alpha(u,v).
\]
\end{lem}

\noindent The proof is given in Appendix~\ref{sec:proofs}.

\begin{remark}
Without the cap $\nu_2$ in \eqref{eq:lambda_seq}, the case $\psi=0$ fails: for $u_l\notin\mathrm{Fix}(D)$ close to $u\in\mathrm{Fix}(D)$ with $r\neq0$, the denoiser step has length $\min\{\nu_0\|r_l\|^2,\nu_1\}\not\to0$, while it vanishes at $u$.
\end{remark}

\begin{lem}\label{lemma: stability}
Suppose that (A1)--(A3), (D1)--(D3) and (S1)--(S4) hold and that $\mathcal C_0>0$. Then, for every $n\ge0$, there exists $\delta_n>0$ such that $f_n$ is well
defined on $\mathcal B_{\delta_n}(v)$, satisfies
$f_n\big(\mathcal B_{\delta_n}(v)\big)\subset\mathcal B_{2\wp}(u_0)$ with $\|f_n(w)-u_0\|<2\wp$, and is continuous at
$w=v$. The sequence $\{\delta_n\}$ can be chosen nonincreasing. Consequently:
\begin{enumerate}
 \item[(i)] If $w_l\to v$, then
 $f_n(w_l)\to u_n$ for every fixed $n\ge0$. In particular, if $(m_l)_{l\ge1}$ is strictly
 increasing and $\omega\in\Omega$ is such that $\bar v^{m_l}(\omega)\to v$, then
 $u_n^{m_l}(\omega)\to u_n$ as $l\to\infty$ for every fixed $n$.
 \item[(ii)] If, in addition, Assumption~\ref{assump:iid} holds, then the event
 $\Omega_0:=\{\omega\in\Omega:\ \bar v^m(\omega)\to v \text{ as } m\to\infty\}$ satisfies
 $\mathbb P(\Omega_0)=1$, and $u_n^m(\omega)\to u_n$ as $m\to\infty$ for every
 $\omega\in\Omega_0$ and every fixed $n$.
\end{enumerate}
\end{lem}
\noindent The proof is given in Appendix~\ref{sec:proofs}.
We are now in a position to provide the stability estimate.
\begin{lem}
\label{lem:L2_stability}
Let the assumptions of Lemma~\ref{lemma: stability}, Assumption~\ref{assump:iid} and (A4) hold. Then, for every fixed $j\ge0$, $\tilde u_j^m\to u_j$ in probability, and
\[
  a_{j,m}^{(p)}:=\mathbb E\big[\|\tilde u_j^m-u_j\|^p\big]\to0\qquad\text{as } m\to\infty,\ \text{for every } p\in(0,\infty).
\]
Moreover, $\mathbb P(n_R^m<j)\to0$, i.e.\ the safeguard is asymptotically inactive up to any fixed index.
\end{lem}

\begin{proof}
Fix $j\ge0$ and let $\delta_{j}>0$ be as in Lemma~\ref{lemma: stability}. Since $\{\delta_n\}$ is nonincreasing, $\|f_k(w)-u_0\|<2\wp<R$ for all $k\le j$ and all $w\in\mathcal B_{\delta_j}(v)$. Hence, on the event $\{\|\bar v^m-v\|<\delta_j\}$, the safeguard is not triggered before step $j$, so $n_R^m\ge j$ and $\tilde u_j^m=u_j^m=f_j(\bar v^m)$.

Let $\varepsilon>0$. By the continuity of $f_j$ at $v$, there is $\delta\in(0,\delta_j]$ such that $\|w-v\|<\delta$ implies $\|f_j(w)-u_j\|<\varepsilon$. Therefore
$\{\|\tilde u_j^m-u_j\|\ge\varepsilon\}\cup\{n_R^m<j\}\subseteq\{\|\bar v^m-v\|\ge\delta\}$, and Chebyshev's inequality together with \eqref{eqn:eta_estimate} gives
\begin{equation}\label{eq:L2_cheb}
  \mathbb P\big(\|\tilde u_j^m-u_j\|\ge\varepsilon\big)+\mathbb P(n_R^m<j)\le 2\,\mathbb P\big(\|\bar\eta^m\|\ge \delta\big)
  \le\frac{2\sigma^2}{m\,\delta^2}\to0 .
\end{equation}
Moreover, $\|\tilde u_j^m-u_j\|\le\|\tilde u_j^m-u_0\|+\|u_0-u_j\|< R+2\wp$ holds pointwise on $\Omega$. Splitting the expectation, we obtain
\[
  \mathbb E\big[\|\tilde u_j^m-u_j\|^p\big]\le\varepsilon^p+(R+2\wp)^p\,\mathbb P\big(\|\tilde u_j^m-u_j\|\ge\varepsilon\big),
\]
and hence $\limsup_{m\to\infty}a^{(p)}_{j,m}\le\varepsilon^p$. Since $\varepsilon>0$ was arbitrary, the claim follows.
\end{proof}

\noindent We can now state our main result of the work.
\begin{thm}
\label{thm: non noisy}
Let Assumptions~\ref{assump:iid}, \ref{assum:existence of a solution} and \ref{assump:denoiser} and conditions (T1)--(T3) hold, let the step sizes satisfy (S1)--(S4), and let \eqref{eq:C_DDIR} hold. Suppose that $\hat u$ be the limit of the
exact-data iterates from Theorem~\ref{Convergence for exact data}, and assume that
$\hat u\in\mathrm{Fix}(D)$. Then,
\vspace{-0.2cm}
\begin{equation}\label{eqn:final_result}
  \lim_{m\to\infty}\mathbb E\Big[\big\|u^m_{n_{\mathrm{dp}}}-\hat u\big\|^p\Big]=0 , \quad \text{ for every } p\in(0,\infty).
\end{equation}
In particular, $u^m_{n_{\mathrm{dp}}}\to\hat u$ in probability.
If, moreover, $u^\dagger$ is the only solution of $\mathcal G(u)=v$ in
$\mathcal B_\wp(u^\dagger)$, then $\hat u=u^\dagger$ and \eqref{eqn:final_result} holds with $\hat u$
replaced by $u^\dagger$.
\end{thm}

\begin{proof}
Let $p\in(0,\infty)$, set $c_p := \max\{1, 2^{p-1}\}$, so that $(a+b)^p\le c_p(a^p+b^p)$ for $a,b\ge0$, and let $\varepsilon > 0$.
Since $u_n\to\hat u$, we can choose $n=n(\varepsilon)$ with
\begin{equation}\label{eq:choice-n}
  \|u_n-\hat u\|^p\le\varepsilon.
\end{equation}
Split $\{0,\dots,n-1\}=\mathcal I_{\neq}\,\dot\cup\,\mathcal I_{=}$ with
$\mathcal I_{\neq}:=\{j<n:\mathcal G(u_j)\neq v\}$ and $\mathcal I_{=}:=\{j<n:\mathcal G(u_j)=v\}$.
For $j\in\mathcal I_{=}$, Proposition~\ref{prop:stationary_DDIR} gives $u_k=u_j$ for all
$k\ge j$, hence $u_j=\hat u$. Both index sets are deterministic and independent of $m$. By (T3), we may assume that $m$ is so large that $N_{\max}(m)> n$.

The events $\mathcal E_m^c$, $\mathcal E_m\cap\{n_{\mathrm{dp}}\ge n\}$ and
$\mathcal E_m\cap\{n_{\mathrm{dp}}=j\}$, $j=0,\dots,n-1$, are pairwise disjoint and cover
$\Omega$. Since $u^m_{n_{\mathrm{dp}}}=\tilde u^m_{n_{\mathrm{dp}}}$,
\begin{equation}\label{eqn:expectation_split_1}
\begin{split}
  \mathbb E\Big[\|u^m_{n_{\mathrm{dp}}}-\hat u\|^p\Big]
  &=\underbrace{\mathbb E\Big[\|u^m_{n_{\mathrm{dp}}}-\hat u\|^p\chi_{\mathcal E_m^c}\Big]}_{\rm I}
   +\underbrace{\mathbb E\Big[\|u^m_{n_{\mathrm{dp}}}-\hat u\|^p
     \chi_{\mathcal E_m\cap\{n_{\mathrm{dp}}\ge n\}}\Big]}_{\rm II}\\
  &\qquad+\underbrace{\sum_{j=0}^{n-1}\mathbb E\Big[\|\tilde u^m_j-\hat u\|^p
     \chi_{\mathcal E_m\cap\{n_{\mathrm{dp}}=j\}}\Big]}_{\rm III}.
\end{split}
\end{equation}
Now, we compute each term of \eqref{eqn:expectation_split_1} one by one. For I term, since $u^m_{n_{\mathrm{dp}}}\in\mathcal B_R(u_0)$ and $\|\hat u-u_0\|\le\|\hat u-u^\dagger\|+\|u^\dagger-u_0\|<2\wp$, we have $\|u^m_{n_{\mathrm{dp}}}-\hat u\|<R+2\wp$ pointwise. Hence, by \eqref{eq:Gamma_c_bound},
\[{\rm I}\le(R+2\wp)^p\,\mathbb P(\mathcal E_m^c)\to0.\]
For term II, we have $\hat u\in\mathcal S_D$, since $\mathcal G(\hat u)=v$, $\hat u\in\mathrm{Fix}(D)$ and $\|\hat u-u_0\|<2\wp$. On the event $\mathcal E_m\cap\{n_{\mathrm{dp}}\ge n\}$, Lemma~\ref{lem:dDDIR_monotonicity} gives $n_{\mathrm{dp}}=\bar n^m$, and \eqref{eq:descent_DDIR} with $\bar u=\hat u$ applies to every index $n\le j<n_{\mathrm{dp}}$. Hence $\|u^m_{n_{\mathrm{dp}}}-\hat u\|\le\|u^m_n-\hat u\|$, and $u_n^m=\tilde u_n^m$ since $n\le n_{\mathrm{dp}}\le n_R^m$. Using \eqref{eq:choice-n}, we obtain
\[
  {\rm II}\le\mathbb E\big[\|\tilde u^m_n-\hat u\|^p\big]
  \le c_p\,\mathbb E\big[\|\tilde u^m_n-u_n\|^p\big]+c_p\,\varepsilon
  = c_p\,a^{(p)}_{n,m}+c_p\,\varepsilon .
\]
By Lemma~\ref{lem:L2_stability}, $a^{(p)}_{n,m}\to0$, so
$\limsup_{m\to\infty}{\rm II}\le c_p\,\varepsilon$.

The III term is a sum of $n$ terms with deterministic indices.
For $j\in\mathcal I_{\neq}$, the pointwise bound $\|\tilde u^m_j-\hat u\|<R+2\wp$ and Lemma~\ref{lem:noearlystop} gives

$$\mathbb E\big[\|\tilde u^m_j-\hat u\|^p\chi_{\{n_{\mathrm{dp}}=j\}}\big]\le(R+2\wp)^p\,\mathbb P(n_{\mathrm{dp}}=j)\to 0.$$
For $j\in\mathcal I_{=}$, we have $u_j=\hat u$, and Lemma~\ref{lem:L2_stability} gives
$\mathbb E\big[\|\tilde u^m_j-\hat u\|^p\chi_{\{n_{\mathrm{dp}}=j\}}\big]\le a^{(p)}_{j,m}\to0$.
Hence ${\rm III}\to0$.\\
Combining the three terms, $\limsup_{m\to\infty}\mathbb E\big[\|u^m_{n_{\mathrm{dp}}}-\hat u\|^p\big]\le c_p\,\varepsilon$, and since $\varepsilon>0$ was arbitrary, \eqref{eqn:final_result} follows. Convergence in probability follows from Markov's inequality. Under the uniqueness assumption, $\hat u=u^\dagger$ by Theorem~\ref{Convergence for exact data}, and $u^\dagger\in\mathrm{Fix}(D)$ by (D2).
\end{proof}

\begin{remark}[On the safeguard]
\label{rem:safeguard}
We remark, that the safeguard in \eqref{eq:seq_dp} is not a projection: it does not modify the iterates, it only stops the iteration if an iterate would leave $\mathcal B_R(u_0)$. By Lemma~\ref{lem:dDDIR_monotonicity}, it is never active on $\mathcal E_m$. By Lemma~\ref{lem:L2_stability}, the probability that it is triggered before any fixed index tends to zero, and along every $\omega\in\Omega_0$ it is eventually inactive up to any fixed index by Lemma~\ref{lemma: stability}. Its only role is to make the output bounded, which turns convergence in probability into convergence in $L^p$ for every $p$. Without the safeguard, and if $\operatorname{dom}(\mathcal G)=U$, the proof of Theorem~\ref{thm: non noisy} with probabilities in place of expectations still yields $u^m_{n_{\mathrm{dp}}}\to\hat u$ in probability. Convergence in $L^p$ then requires a uniform bound on $\mathbb E\|u^m_{n_{\mathrm{dp}}}-\hat u\|^q$ for some $q>p$, which holds, for example, if $\|\mathcal G(u)-v\|\le L_{\mathcal G}\|u-u^\dagger\|$ for all $u\in U$.
\end{remark}

\subsection{Inexact fixed points}\label{ssec:inexact}
 We now show that (D2), and the assumption $\hat u\in\mathrm{Fix}(D)$ in Theorem~\ref{thm: non noisy}, can be replaced by a quantitative condition if the denoiser weights $\alpha_n$ are summable. Let
\vspace{-0.2cm}
\begin{equation}\label{eq:inexact_cond}
\varepsilon_D:=\|u^\dagger-D(u^\dagger)\|,\quad A_\alpha:=\sum_{n=0}^\infty\alpha_n<\infty,\quad
\|u_0-u^\dagger\|^2+2\nu_2\,\wp\,\varepsilon_D\,A_\alpha<\wp^2 .
\end{equation}
The last condition holds if the initial error is smaller than $\wp$ and $\varepsilon_D A_\alpha$ is small. It reduces to (A1) if $\varepsilon_D=0$.
\begin{prop}\label{prop:inexact}
Suppose that (A1)--(A3), (D1) and (S1)--(S4) hold, that $\mathcal C_D>0$, and \eqref{eq:inexact_cond} holds. Then, on $\mathcal E_m$, for every $0\le j<\bar n^m$:
\begin{enumerate}
\item[(i)] $u_j^m,u_{j+1}^m\in\mathcal B_\wp(u^\dagger)$, $\|u^m_{j+1}-u_0\|<2\wp$, and
\[
\|u_{j+1}^m-u^\dagger\|^2\le\|u_j^m-u^\dagger\|^2-2\,\mathcal C_D\|r_j^m\|^2+2\nu_2\wp\,\varepsilon_D\,\alpha_j.
\]
\item[(ii)] $\sum_{i=0}^{j}\|r_i^m\|^2\le\wp^2/(2\mathcal C_D)$, and the safeguard is not active, i.e.\ $n_{\mathrm{dp}}=\bar n^m$.
\item[(iii)] For every $\bar u\in\mathcal S$ (not necessarily in $\mathrm{Fix}(D)$),
\[
\|u_{j+1}^m-\bar u\|^2\le\|u_j^m-\bar u\|^2-2\,\mathcal C_D\|r_j^m\|^2+8\nu_2\wp\,\|\bar u-D(\bar u)\|\,\alpha_j .
\]
\end{enumerate}
In particular, Theorem~\ref{thm:dDDIR_termination} holds with $\|u_0-u^\dagger\|$ replaced by $\wp$. The same statements hold for the exact-data iteration for all $n\ge0$, with $\mathcal C_0$ in place of $\mathcal C_D$, and Theorem~\ref{Convergence for exact data} remains valid with $\|\hat u-u^\dagger\|<\wp$.
\end{prop}

\begin{proof}
We follow the proof of Lemma~\ref{lem:dDDIR_monotonicity}. Term~I is estimated as there, since it uses only $\mathcal G(\bar u)=v$ and the TCC on $\mathcal B_{2\wp}(u_0)$. For term~II with $\bar u\in\mathcal S$, Lemma~\ref{lem:relaxed_denoiser} gives
\begin{align*}
-2\lambda_j^m\langle u_j^m-\bar u,\Psi_{\alpha_j}(u_j^m)\rangle
&=-2\lambda_j^m(\langle u_j^m-\bar u,\Psi_{\alpha_j}(u_j^m) -\Psi_{\alpha_j}(\bar u)\rangle+ \alpha_j\langle u_j^m-\bar u,\Psi(\bar u)\rangle )\\
&\le 2\nu_2\,\alpha_j\,\|u_j^m-\bar u\|\,\|\Psi(\bar u)\|,
\end{align*}
where we used (S4). For $\bar u=u^\dagger$, we argue by induction. If $\|u_i^m-u^\dagger\|<\wp$ for $i\le j$ and (i) holds for all $i<j$, then the above bound with $\|u^m_j-u^\dagger\|<\wp$ gives the inequality in (i), and telescoping yields
\[
\|u_{j+1}^m-u^\dagger\|^2+2\mathcal C_D\sum_{i=0}^{j}\|r_i^m\|^2\le\|u_0-u^\dagger\|^2+2\nu_2\wp\varepsilon_D\sum_{i=0}^{j}\alpha_i<\wp^2
\]
by \eqref{eq:inexact_cond}. This proves (i) and the first part of (ii). The safeguard is inactive since $\|u_{j+1}^m-u_0\|<2\wp<R$, and $n_{\mathrm{dp}}=\bar n^m$ follows as in Lemma~\ref{lem:dDDIR_monotonicity}. For (iii), note that $\|u_j^m-\bar u\|\le\|u_j^m-u_0\|+\|u_0-\bar u\|\le4\wp$. The termination bound follows from (ii) as in the proof of Theorem~\ref{thm:dDDIR_termination}.

For exact data, the same computation with $\bar\eta^m=0$ gives $\|u_{n+1}-u^\dagger\|^2\le\|u_n-u^\dagger\|^2-2\mathcal C_0\|r_n\|^2+c\,\alpha_n$ with $c:=2\nu_2\wp\varepsilon_D$, for all $n$. Hence $\|u_n-u^\dagger\|<\wp$, the residuals are square-summable, and $\|u_n-u^\dagger\|^2+c\sum_{k\ge n}\alpha_k$ is nonincreasing and bounded below, since $\sum_{k\ge n}\alpha_k\to0$, the sequence $\|u_n-u^\dagger\|$ converges. The proof of Theorem~\ref{Convergence for exact data} uses only these two facts, (S3) and $\|u_n-u^\dagger\|\le\wp$, and therefore carries over. Finally, $\|\hat u-u^\dagger\|^2\le\|u_0-u^\dagger\|^2+cA_\alpha<\wp^2$.
\end{proof}

\begin{thm}\label{thm:inexact_main}
Let Assumption~\ref{assump:iid}, Assumption~\ref{assum:existence of a solution}, (D1), (D3), conditions (T1)--(T3) and (S1)--(S4) hold, and assume $\mathcal C_D>0$ and \eqref{eq:inexact_cond}. Let $\hat u$ be the limit of the exact-data iterates. Then, for every $p\in(0,\infty)$,
\[
\lim_{m\to\infty}\mathbb E\Big[\big\|u^m_{n_{\mathrm{dp}}}-\hat u\big\|^p\Big]=0 .
\]
If $u^\dagger$ is the only solution of $\mathcal G(u)=v$ in $\mathcal B_\wp(u^\dagger)$, then $\hat u=u^\dagger$.
\end{thm}

\begin{proof}
Lemmas~\ref{lem:one_step}, \ref{lemma: stability} and \ref{lem:L2_stability}, Proposition~\ref{prop:stationary_DDIR} and Lemma~\ref{lem:noearlystop} do not use (D2): where they refer to Lemma~\ref{lemma: monotonicity for exact data}, they only need $\|u_n-u_0\|<2\wp$, which holds by Proposition~\ref{prop:inexact}. Hence terms I and III in the proof of Theorem~\ref{thm: non noisy} are treated as there. For term II, $\hat u\in\mathcal S$ by Proposition~\ref{prop:inexact}, and Proposition~\ref{prop:inexact}(iii) gives, on $\mathcal E_m\cap\{n_{\mathrm{dp}}\ge n\}$,
\[
\|u^m_{n_{\mathrm{dp}}}-\hat u\|^2\le\|u^m_n-\hat u\|^2+c_{\hat u}\,t_n,\qquad c_{\hat u}:=8\nu_2\wp\|\hat u-D(\hat u)\|,\qquad t_n:=\sum_{j\ge n}\alpha_j .
\]
With $q:=p/2$ and $c_q:=\max\{1,2^{q-1}\}$, this yields $\|u^m_{n_{\mathrm{dp}}}-\hat u\|^p\le c_q\big(\|\tilde u^m_n-\hat u\|^p+(c_{\hat u}t_n)^{q}\big)$. Choosing $n$ in \eqref{eq:choice-n} so large that also $(c_{\hat u}t_n)^q\le\varepsilon$, we obtain $\limsup_m{\rm II}\le c_q(c_p+1)\varepsilon$, and the proof is completed as before.
\end{proof}

\begin{remark}
Theorem~\ref{thm:inexact_main} covers denoisers that only approximately preserve the exact solution, such as the TV proximal map for piecewise constant images and learned denoisers. It requires $\sum_n\alpha_n<\infty$, for instance $\alpha_n=\alpha_0(n+1)^{-s}$ with $s>1$, and thereby gives a theoretical reason for letting the denoiser strength decay. Condition \eqref{eq:inexact_cond} quantifies the trade-off: a denoiser that alters $u^\dagger$ more (larger $\varepsilon_D$) must be switched off faster (smaller $A_\alpha$) or capped more strongly (smaller $\nu_2$).
\end{remark}

\section{Numerical experiments and discussion}\label{sec:numerics}

In this section, we examine the reconstruction behaviour of \texttt{SDIR} (Algorithm~\ref{alg:DDIR}) on two test problems, image deblurring with a learned denoiser and phase retrieval with a total-variation denoiser, compare it with related methods, and check to what extent the assumptions of the theory are met.~\footnote{A third, nonlinear test problem, the identification of a slowness function from travel times governed by an eikonal equation, is reported in Appendix~\ref{sec:eikonal}.} All problems are discretized, so that $U$ and $V$ are Euclidean spaces. We demonstrate numerical gains, while at the end verifying our theory.

\subsection{Test problems}
\subsubsection{Image deblurring}
\label{ssec:deblur}
As in~\cite{CRV02}, we consider the forward operator
$\mathcal{G}: L^2(\Delta) \to L^2(\Delta)$, $\Delta \subset \mathbb{R}^2$, given by convolution with a Gaussian function,
\begin{align*}
(\mathcal{G}u)(w_1, w_2) &= \int_{\Delta} \mathcal{A}_\varphi(w_1 - w_1',\, w_2 - w_2') \, u(w_1', w_2') \, dw_1' \, dw_2',\\
\mathcal{A}_\varphi(w_1, w_2) &= \frac{1}{2\pi \varphi^2} \exp\Big(-\frac{w_1^2 + w_2^2}{2\varphi^2}\Big),
\end{align*}
where $\varphi > 0$ controls the strength of the blur. The domain $\Delta$ is discretized by a $256 \times 256$ uniform pixel grid, and $\mathcal{G}$ is approximated by the discrete convolution
$$
(Gu)_{i,j} = \sum_{k,\ell} A_\varphi(i - k, j - \ell) \, u_{k,\ell}, \qquad i, j, k, \ell \in \{0, \ldots, 255\},
$$
evaluated by the fast Fourier transform and we use $\varphi = 1.5$ pixels. The kernel is normalized to
unit mass and is symmetric, so that $\mathcal{G}$ is self-adjoint with $\|\mathcal{G}\|=1$.
\subsubsection{Phase retrieval (phaseless tomography)}
\label{ssec:phase}
For our second test problem, we aim to recover $u$ from intensity-only data $|\mathcal{G}_c u|^2$, where $\mathcal{G}_c  \in \mathbb{R}^{p \times n}$ is the discrete Radon transform, implemented with the \texttt{radon} function of \texttt{skimage.transform} with 60 projection angles uniformly distributed in $[1^\circ, 180^\circ]$, see~\cite{FS20}. The forward operator is
\begin{equation}\label{eqn:model_PR_compact}
\mathcal{G}_p(u) := |\mathcal{G}_c u|^2 ,
\end{equation}
where $|\cdot|^2$ is applied entrywise. Its derivative is $\mathcal G_p'(u)h=2(\mathcal G_cu)\odot(\mathcal G_ch)$ and $\mathcal G_p'(u)^*r=2\,\mathcal G_c^\top\big((\mathcal G_cu)\odot r\big)$. The problem has a global sign ambiguity, $\mathcal G_p(u)=\mathcal G_p(-u)$, and $\mathcal G_p'(0)=0$.

\subsection{Experimental setup}\label{ssec:num_setup}

\subsubsection{Data, step sizes and stopping rule}
For each problem, the measurements are generated as
$v_i=\mathcal G(u^\dagger)+\eta_i$, $i=1,2,\dots$, where the $\eta_i$ are i.i.d.\
centered Gaussian vectors with covariance $\varsigma^2 I$. The standard deviation
$\varsigma$ is chosen such that every single measurement carries a relative noise level
of $10\%$, i.e.\ $\varsigma\sqrt{N}=0.1\,\|\mathcal G(u^\dagger)\|$, where $N$ is the
number of data entries. Consequently, $\sigma^2=\mathbb E\|v_1-v\|^2=N\varsigma^2$ in
Assumption~\ref{assump:iid}, and the averaged data $\bar v^m$ carry an expected relative
noise level of $10\%/\sqrt m$. We consider $m\in\{4,16,64,256,1024\}$. For every realization, one stream $v_1,v_2,\dots$ is drawn, and $\bar v^m$ and $z_m$ are updated recursively as $m$ increases, so that the experiments for different $m$ are nested, as in Lemma~\ref{lemma: stability}(ii), and $z_m$ is computed from the data only. Every experiment is repeated for 5 (deblurring) and 10 (phase retrieval) independent streams, and we report the sample mean and standard deviation.

All methods that operate on averaged data are stopped by the statistical discrepancy
principle \eqref{eq:seq_dp}, with
\begin{equation}\label{eq:num_tau}
  \tau_m=\tau_0\,(1+\log m)^{\varrho},\qquad \tau_0=1.02,\quad \varrho=0.1 ,
\end{equation}
which increases slowly to infinity and satisfies (T1)--(T2), and with the budget \\
$N_{\max}(m)=N_0\max\{1,\sqrt{m/64}\}$, which satisfies (T3). In the implementation we take $R=\infty$, i.e.\ the safeguard in \eqref{eq:seq_dp} is switched off. All iterates remained bounded in the experiments, so that a large finite $R$ would not change any result.
The step sizes are given by \eqref{eq:mu_seq}--\eqref{eq:lambda_seq}, and the constants $\gamma_0,\gamma_1,\nu_0,\nu_1,\nu_2$ are reported directly in Table~\ref{tab:setup}.  The weights of the denoiser decay like $\alpha_n=\alpha_0(n+1)^{-s}$.

\subsubsection{Methods}
In our experiments we compare \texttt{SDIR} with,
\begin{itemize}
 \item \texttt{DDIR} ($m=1$)~\cite{BGJJ26}: the same iteration on a single measurement
 $v_1$, stopped by $\|\mathcal G(u_n)-v_1\|\le1.1\,\|\eta_1\|$,
 \item \texttt{DDIR} (oracle $\delta_m$): the same iteration on $\bar v^m$, stopped by
 $\|\mathcal G(u_n^m)-\bar v^m\|\le\tau_m\delta_m$ with $\delta_m:=\|\bar\eta^m\|$, which isolates the effect of
 estimating $\sigma$ by $z_m/\sqrt m$,
 \item Landweber-SDP~\cite{JW23,HNS95}: \texttt{SDIR} with $\lambda_n^m\equiv0$,
 \item RED-SDP~\cite{REM17}: $u_{n+1}^m=u_n^m-\mu_n^m\big(\mathcal G'(u_n^m)^*(\mathcal G(u_n^m)-\bar v^m)+\omega_{\rm RED}(u_n^m-D(u_n^m))\big)$ with a fixed weight $\omega_{\rm RED}$,
 \item PnP-PGD-SDP~\cite{VBW13}: $u_{n+1}^m=D_\beta\big(u_n^m-\mu_n^m\mathcal G'(u_n^m)^*
 (\mathcal G(u_n^m)-\bar v^m)\big)$ with $D_\beta=\beta D+(1-\beta)I$.
\end{itemize}
All methods use the data step size \eqref{eq:mu_seq}, and the last three are stopped by \eqref{eq:seq_dp}. RED-SDP and PnP-PGD-SDP may not reach
the discrepancy level and such runs stop at $N_{\max}(m)$ and are marked by an asterisk.

\subsubsection{Denoisers}
For deblurring, $D=I-\mathcal{N}_\theta$ is a residual convolutional network of DnCNN type~\cite{ZZCMZ17} with eight $3\times3$ convolutional layers, $32$ channels and ReLU activations. It was trained on $48\times48$ patches of $16$ images of \texttt{scikit-image} and their half-scale versions (the test image \texttt{cameraman} is excluded), corrupted by Gaussian noise with standard deviation drawn uniformly from $[0,0.1]$. Training consisted of $3000$ Adam iterations~\cite{KP14} on the mean squared error, followed by $250$ iterations on the loss $\mathrm{MSE}+10\,\max\{0,0.02-\lambda_{\min}(\mathrm{sym}\,J_{\mathcal{N}_\theta})\}^2$, in the spirit of~\cite{WCL24}. By Lemma~\ref{lem:relaxed_denoiser}, $D$ is pseudo-contractive if and only if $\mathcal{N}_\theta=\Psi$ is monotone, i.e.\ $\lambda_{\min}(\mathrm{sym}\,J_{\mathcal{N}_\theta})\ge0$. The smallest eigenvalue is estimated on $96\times96$ patches by six steps of the power method, using Jacobian-vector products. 

For phase retrieval, $D$ is the proximal map of $w\,\mathrm{TV}$ with $w=0.005$, computed by 30 iterations of Chambolle's algorithm~\cite{Cha04}. As a proximal map of a convex functional, it is firmly non-expansive, so (D1) holds with $p_c=0$ and (D3) holds, while (D2) holds only approximately since $\mathrm{Fix}(D)$ contains only constants.

\begin{table}[htbp]
\centering\scriptsize\setlength{\tabcolsep}{3pt}
\caption{Problem-specific settings and the parameters selected on a separate noise realization.}
\label{tab:setup}
\begin{tabular}{lcc}\toprule
 & Deblurring & Phase retrieval \\ \midrule
Unknown $u$ & $256\times256$ & $64\times64$ (disc, 3096 pixels) \\
Data $v_i$ & $256\times256$ & $3806$ \\
Noise std.\ per entry $\varsigma$ & 5.76e-02 & 2.91e-03 \\
Denoiser $D$ & CNN & TV prox, $w=0.005$ \\
Initial guess $u_0$ & $0$ & $c\,{1}_{\rm disc}$ \\
Tolerance $\tau_0$, $\varrho$ & 1.02, 0.1 & 1.02, 0.1 \\
Budget $N_0$ & 500 & 2000 \\
$\gamma_0$, $\gamma_1$ & 0.5, 1.5 & 1.4, 12.0 \\
$\nu_0$, $\nu_1$, $\nu_2$ & 0.2, 1.0, 2.0 & 8.0, 0.5, 1.0 \\
$\alpha_0$, $s$ in $\alpha_n=\alpha_0(n+1)^{-s}$ & 0.9, 0.1 & 0.9, 0.5 \\
RED: $\omega_{\rm RED}$ & 0.2 & 0.002 \\
PnP: $\beta$ & 0.3 & 0.02 \\
\bottomrule\end{tabular}

\end{table}

\subsection{Convergence behaviour}
\label{ssec:num_conv}
\begin{figure}[htbp]
\centering
\includegraphics[width=1.0\textwidth]{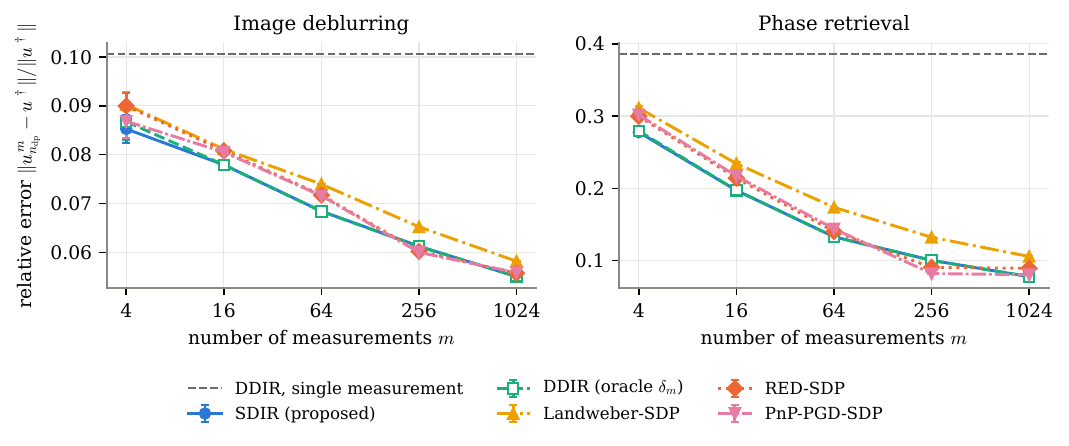}
\caption{Relative error at the stopping index versus the number of measurements $m$
(mean $\pm$ standard deviation over the noise realizations). }
\label{fig:error_vs_m}
\end{figure}

\begin{figure}[htbp]
\centering
\includegraphics[width=1.0\textwidth]{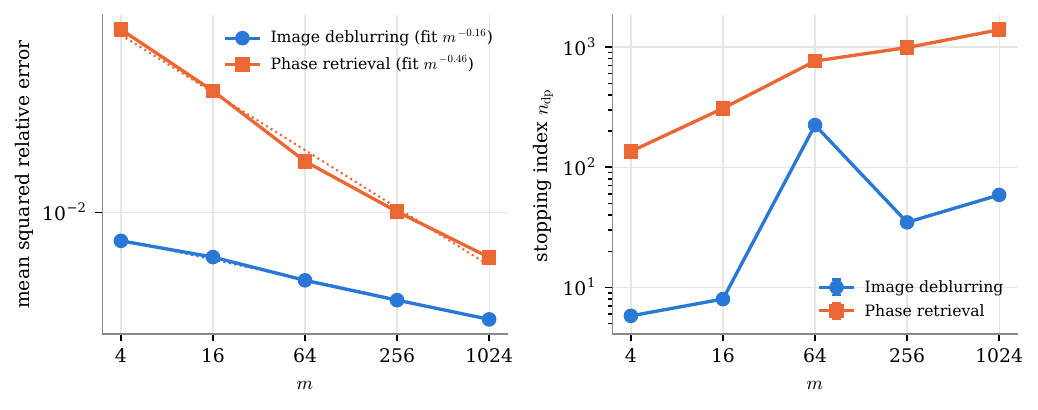}
\caption{\texttt{SDIR}: empirical mean squared relative error with least-squares fit (left) and stopping index
$n_{\mathrm{dp}}$ (right, mean $\pm$ standard deviation) versus $m$.}
\label{fig:mse_stop}
\end{figure}

Figure~\ref{fig:error_vs_m} and Table~\ref{tab:main} report the relative error
$\|u^m_{n_{\mathrm{dp}}}-u^\dagger\|/\|u^\dagger\|$ at the stopping index as a function of
$m$. For both problems, the error of \texttt{SDIR} decreases monotonically as $m$
increases. The standard deviations over the noise realizations are small (below 2\% of the mean for $m\ge64$), i.e.\ the approximate solution concentrates around its mean, consistent with the convergence in probability of Theorem~\ref{thm: non noisy}. Figure~\ref{fig:mse_stop} (left) shows the
empirical mean squared error $\mathbb E\left[\|u^m_{n_{\mathrm{dp}}}-u^\dagger\|^2/\|u^\dagger\|^2\right]$. 


The stopping index grows with $m$ (Figure~\ref{fig:mse_stop}, right), since the
discrepancy level $\tau_mz_m/\sqrt m$ decreases, and in accordance with the bound
$n_{\mathrm{dp}}=\mathcal O(m/\tau_m^2)$ of Theorem~\ref{thm:dDDIR_termination} the
growth is sublinear. The one exception to the monotone growth is deblurring with $m=64$, where the iteration performs about 224 iterations, since its residual approaches the discrepancy level only slowly near a stationary point of the iteration (Section~\ref{ssec:num_semi}). Finally, the estimator $z_m$ of $\sigma$ is accurate. Over all runs we observe
$0.99\le z_m/\sigma\le1.01$, so that the first condition in the definition \eqref{eqn:event} of $\mathcal E_m$
holds in every run. The second condition is discussed in Section~\ref{ssec:num_theory}.

\begin{table}[htbp]
\centering\scriptsize\setlength{\tabcolsep}{3pt}
\caption{Mean relative error at the stopping index with the mean stopping index (given in
parentheses). An asterisk indicates that the majority of runs reached the budget
$N_{\max}(m)$ without satisfying the discrepancy criterion.}
\label{tab:main}
\begin{tabular}{lccccc}\toprule
Method & $m=4$ & $m=16$ & $m=64$ & $m=256$ & $m=1024$ \\ \midrule
\multicolumn{6}{l}{\textbf{Image deblurring} (5 noise realizations)}\\ \midrule
\texttt{SDIR} & \textbf{0.0853}\,\tiny{(6)} & \textbf{0.0779}\,\tiny{(8)} & \textbf{0.0684}\,\tiny{(224)} & 0.0613\,\tiny{(35)} & \textbf{0.0550}\,\tiny{(59)} \\
\texttt{DDIR} (oracle $\delta_m$) & 0.0867\,\tiny{(6)} & \textbf{0.0779}\,\tiny{(8)} & \textbf{0.0684}\,\tiny{(233)} & 0.0612\,\tiny{(35)} & 0.0551\,\tiny{(58)} \\
Landweber-SDP & 0.0902\,\tiny{(5)} & 0.0811\,\tiny{(7)} & 0.0740\,\tiny{(10)} & 0.0652\,\tiny{(19)} & 0.0582\,\tiny{(41)} \\
RED-SDP & 0.0900\,\tiny{(5)} & 0.0808\,\tiny{(7)} & 0.0717\,\tiny{(11)} & 0.0602\,\tiny{(32)} & 0.0557\,\tiny{(2000$^{\ast}$)} \\
PnP-PGD-SDP & 0.0868\,\tiny{(6)} & 0.0805\,\tiny{(7)} & 0.0716\,\tiny{(11)} & \textbf{0.0600}\,\tiny{(35)} & 0.0559\,\tiny{(2000$^{\ast}$)} \\
\texttt{DDIR} ($m=1$) & \multicolumn{5}{c}{0.1007\,\tiny{(4)} \ (independent of $m$)} \\
\midrule
\multicolumn{6}{l}{\textbf{Phase retrieval} (10 noise realizations)}\\ \midrule
\texttt{SDIR} & \textbf{0.278}\,\tiny{(136)} & \textbf{0.197}\,\tiny{(309)} & \textbf{0.133}\,\tiny{(765)} & 0.100\,\tiny{(991)} & \textbf{0.078}\,\tiny{(1393)} \\
\texttt{DDIR} (oracle $\delta_m$) & 0.279\,\tiny{(133)} & \textbf{0.197}\,\tiny{(308)} & \textbf{0.133}\,\tiny{(766)} & 0.100\,\tiny{(992)} & \textbf{0.078}\,\tiny{(1387)} \\
Landweber-SDP & 0.311\,\tiny{(82)} & 0.234\,\tiny{(156)} & 0.174\,\tiny{(302)} & 0.132\,\tiny{(581)} & 0.106\,\tiny{(1124)} \\
RED-SDP & 0.300\,\tiny{(90)} & 0.214\,\tiny{(189)} & 0.140\,\tiny{(468)} & 0.091\,\tiny{(4000$^{\ast}$)} & 0.089\,\tiny{(8000$^{\ast}$)} \\
PnP-PGD-SDP & 0.302\,\tiny{(88)} & 0.217\,\tiny{(182)} & 0.144\,\tiny{(424)} & \textbf{0.082}\,\tiny{(4000$^{\ast}$)} & 0.081\,\tiny{(8000$^{\ast}$)} \\
\texttt{DDIR} ($m=1$) & \multicolumn{5}{c}{0.386\,\tiny{(54)} \ (independent of $m$)} \\
\bottomrule\end{tabular}

\end{table}

\subsection{Comparison results}\label{ssec:num_comp}

\begin{figure}[htbp]
\centering
\includegraphics[width=\textwidth]{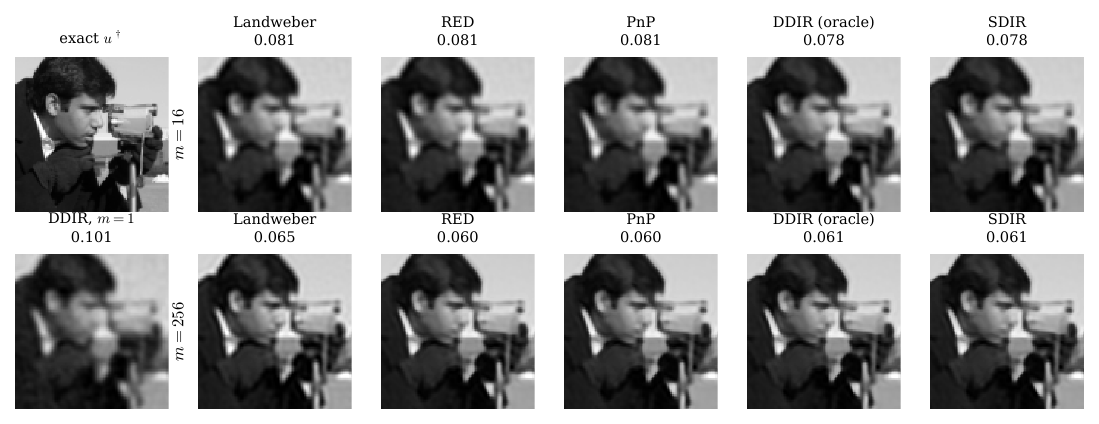}
\caption{Deblurring: detail ($100\times100$ pixels) of the reconstructions for $m=16$ (top) and $m=256$ (bottom) with relative errors.}
\label{fig:recon_deblur}

\vspace{0.6em}
\includegraphics[width=\textwidth]{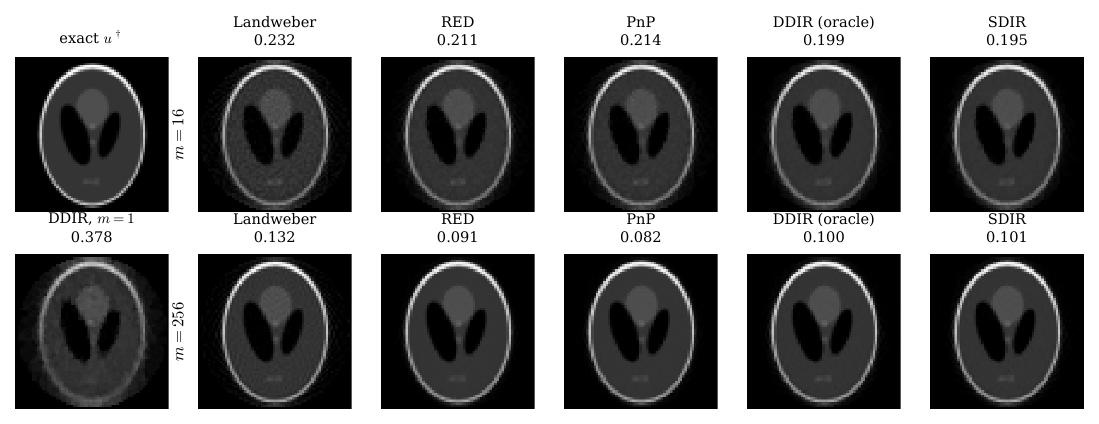}
\caption{Phase retrieval: reconstructions for $m=16$ (top) and $m=256$ (bottom).}
\label{fig:recon_phase}

\vspace{0.6em}
\includegraphics[width=\textwidth]{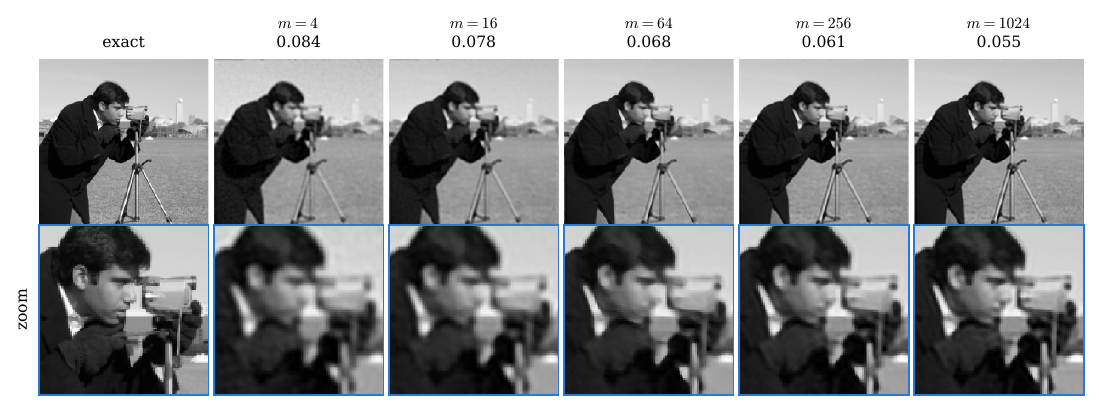}
\caption{Deblurring: \texttt{SDIR} reconstructions for an increasing number of
measurements (first noise realization). The bottom row shows a zoom.}
\label{fig:dddir_vs_m}
\end{figure}

\texttt{DDIR} applied to a single measurement attains relative errors of $0.1007$ (deblurring) and $0.386$ (phase retrieval). \texttt{SDIR} improves on these already for $m=4$ and reduces them by factors of $1.8$ and $5.0$ at $m=1024$, without any knowledge of the noise level. Its results are practically identical to those of \texttt{DDIR} with the oracle noise level, see Table~\ref{tab:main}. The denoiser improves on Landweber-SDP for every $m$, e.g.\ from $0.0740$ to $0.0684$ (deblurring) and from $0.174$ to $0.133$ (phase retrieval) at $m=64$. RED-SDP and PnP-PGD-SDP attain comparable accuracy but \texttt{SDIR} is the most accurate method for $m\le64$ and at $m=1024$ in both problems, whereas the fixed-weight methods are slightly more accurate at $m=256$. However, their fixed weights introduce a bias that does not vanish with the noise level, so for large $m$ their residual stalls above the discrepancy level and they run to the iteration budget. At $m=1024$, for instance, they need $2000$ iterations for deblurring ($217$\,s) and $8000$ for phase retrieval ($98$\,s), compared with $59$ ($6.7$\,s) and $1393$ ($17.5$\,s) for \texttt{SDIR}. The PSNR and SSIM values in Table~\ref{tab:quality} and the reconstructions in Figures~\ref{fig:recon_deblur}--\ref{fig:dddir_vs_m} lead to the same conclusions.

\begin{table}[htbp]
\centering\scriptsize\setlength{\tabcolsep}{3pt}
\caption{Mean PSNR (dB) and SSIM of the reconstructions at the stopping index.}
\label{tab:quality}
\begin{tabular}{llcccc}\toprule
 & & \multicolumn{2}{c}{$m=16$} & \multicolumn{2}{c}{$m=256$} \\ \cmidrule(lr){3-4}\cmidrule(lr){5-6}
Problem & Method & PSNR & SSIM & PSNR & SSIM \\ \midrule
Image deblurring & \texttt{SDIR} & 26.80 & 0.808 & 28.89 & 0.867 \\
 & \texttt{DDIR} (oracle $\delta_m$) & 26.80 & 0.808 & 28.90 & 0.867 \\
 & Landweber-SDP & 26.45 & 0.802 & 28.35 & 0.862 \\
 & RED-SDP & 26.49 & 0.804 & 29.04 & 0.867 \\
 & PnP-PGD-SDP & 26.52 & 0.805 & 29.07 & 0.867 \\
 & \texttt{DDIR} ($m=1$) & 24.58 & 0.719 & \multicolumn{2}{c}{--} \\
\midrule
Phase retrieval & \texttt{SDIR} & 27.24 & 0.891 & 33.09 & 0.964 \\
 & \texttt{DDIR} (oracle $\delta_m$) & 27.22 & 0.890 & 33.10 & 0.964 \\
 & Landweber-SDP & 25.74 & 0.791 & 30.70 & 0.898 \\
 & RED-SDP & 26.51 & 0.848 & 33.98 & 0.974 \\
 & PnP-PGD-SDP & 26.40 & 0.842 & 34.85 & 0.978 \\
 & \texttt{DDIR} ($m=1$) & 21.39 & 0.662 & \multicolumn{2}{c}{--} \\
\bottomrule\end{tabular}

\end{table}

\subsection{Semi-convergence and the role of the adaptive weight}\label{ssec:num_semi}
\begin{figure}[htbp]
\centering
\captionsetup{font=small,justification=raggedright,singlelinecheck=false}
\begin{minipage}[t]{0.60\textwidth}
\centering
\includegraphics[width=\linewidth]{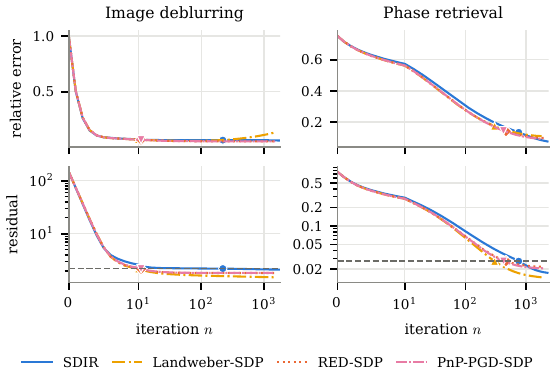}
\caption{Error (top) and residual (bottom) versus the iteration index for $m=64$ (first
noise realization); symbols mark the stopping index. The dashed line is the discrepancy level $\tau_mz_m/\sqrt m$.}
\label{fig:semiconv}
\end{minipage}\hfill
\begin{minipage}[t]{0.375\textwidth}
\centering
\includegraphics[width=\linewidth]{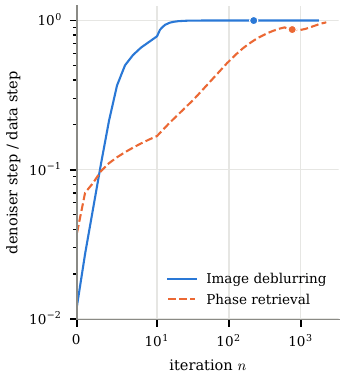}
\caption{\texttt{SDIR}, $m=64$: ratio of the norms of the denoiser step and the data
step. The dots mark the stopping index.}
\label{fig:lambda}
\end{minipage}
\end{figure}

To examine the behaviour of the iteration around the stopping index, we continue all
methods for $1500$ iterations beyond $n_{\mathrm{dp}}$ for $m=64$ and record the error and the residual, see Figure~\ref{fig:semiconv}. For deblurring, the Landweber iteration exhibits the typical
semi-convergence. For \texttt{SDIR}, in contrast, the residual levels off at the discrepancy level and the error stays essentially constant after $n_{\mathrm{dp}}$, so that the denoiser stabilizes the iteration and the choice of the stopping index is less critical. For phase retrieval, the errors of all methods, including Landweber-SDP, keep decreasing during the $1500$ additional iterations.

Figure~\ref{fig:semiconv} also shows that the statistical discrepancy principle is
conservative, most clearly for phase retrieval (it stops the iteration well before the error attains its minimum). This is a
known property of discrepancy-type rules for white noise in high dimensions~\cite{BM12,BHR18}.

Figure~\ref{fig:lambda} shows the ratio $\lambda_n^m\|\Psi_{\alpha_n}(u_n^m)\|/(\mu_n^m\|\mathcal G'(u_n^m)^*r_n^m\|)$ of the denoiser step to the data step. The data step dominates initially, and the two steps become comparable as the iterate approaches the data. Since (D2) holds only approximately, $\Psi_{\alpha_n}(u^\dagger)\neq0$, and the iteration approaches a stationary point where both steps nearly cancel and the residual stays positive. The iteration terminates if this residual lies below $\tau_mz_m/\sqrt m$, and otherwise reaches the budget. The decay $\alpha_n\to0$ counteracts this effect, see Remark~\ref{rem:alpha_role}. For phase retrieval, $s=0.1$ stagnated at the budget on the tuning realization, whereas $s=0.5$ terminates in all runs. Since $s=0.5$ does not give a summable sequence $\{\alpha_n\}$, Theorem~\ref{thm:inexact_main} does not apply here. The summable case is discussed in Section~\ref{ssec:num_theory}.

\subsection{Empirical properties of the denoisers}\label{ssec:num_denoiser}

Our analysis requires pseudo-contractivity (D1), whereas \texttt{DDIR}~\cite{BGJJ26} requires $q$-contractivity with $q<1$. Table~\ref{tab:denoiser} reports empirical counterparts. For random pairs $(x,y)$, obtained by perturbing noisy, blurred and shifted test images by $10^{-3}$, $10^{-2}$ and $10^{-1}$, we compute the Lipschitz ratio $\|D(x)-D(y)\|/\|x-y\|$ and the monotonicity ratio $\langle\Psi(x)-\Psi(y),x-y\rangle/\|\Psi(x)-\Psi(y)\|^2$, $\Psi=I-D$. By Lemma~\ref{lem:relaxed_denoiser}, its minimum $\rho$ gives the empirical constant $p_c=\max\{0,1-2\rho\}$. For the learned denoiser, we also compute $\|J_D(x)\|$ and $\lambda_{\min}(\mathrm{sym}\,J_\Psi(x))$ at four test images by $40$ power-method steps. $D$ is pseudo-contractive if and only if the latter is nonnegative for all $x$ (Remark~\ref{rem:ass_D1}).

\begin{table}[htbp]
\centering\scriptsize\setlength{\tabcolsep}{3pt}
\caption{Upper part: extreme values over random
pairs $(x,y)$, $\Psi=I-D$. Lower part: extreme values of Jacobian quantities of the learned
denoiser over four test images, computed by the power method.}
\label{tab:denoiser}
\begin{tabular}{lccc}\toprule
Denoiser & $\max\frac{\|D x-D y\|}{\|x-y\|}$ & $\min\frac{\langle \Psi x-\Psi y,x-y\rangle}{\|\Psi x-\Psi y\|^2}$ & empirical $p_c$ \\ \midrule
TV prox, $w=0.005$ (phase retrieval) & 0.937 & 2.407 & 0.000 \\
TV prox, $w=0.1$ (eikonal) & 0.207 & 1.022 & 0.000 \\
CNN, MSE pre-training & 0.683 & 1.026 & 0.000 \\
CNN, with (D1) penalty & 0.570 & 1.032 & 0.000 \\
\midrule
 & $\max_x\|J_D(x)\|$ & $\min_x\lambda_{\min}(\mathrm{sym}\,J_\Psi(x))$ & \\ \midrule
CNN, MSE pre-training & 2.747 & $-0.916$ & -- \\
CNN, with (D1) penalty & 1.727 & $-0.304$ & -- \\
\bottomrule\end{tabular}

\end{table}

The TV proximal maps are non-expansive and satisfy (D1) with $p_c=0$. For the learned denoiser, the random-pair test detects no violation, but the Jacobian reveals expansive directions, $\|J_D(x)\|\le1.73$. Hence $D$ is not $q$-contractive, and the assumptions of~\cite{BGJJ26} fail. Fine-tuning reduces the worst violation of monotonicity, $-\min_x\lambda_{\min}(\mathrm{sym}\,J_\Psi(x))$, from $0.94$ to $0.31$. It does not remove it entirely, since the penalty acts on $96\times96$ patches, so (D1) holds only approximately. Since the proofs use (D1) only along the iterates, we also evaluate the monotonicity ratio over all pairs of iterates for $m=256$, its minimum is $-0.0015$ (marginal violation).

\subsection{Agreement with the theory}\label{ssec:num_theory}

\begin{figure}[htbp]
\centering
\includegraphics[width=1\textwidth]{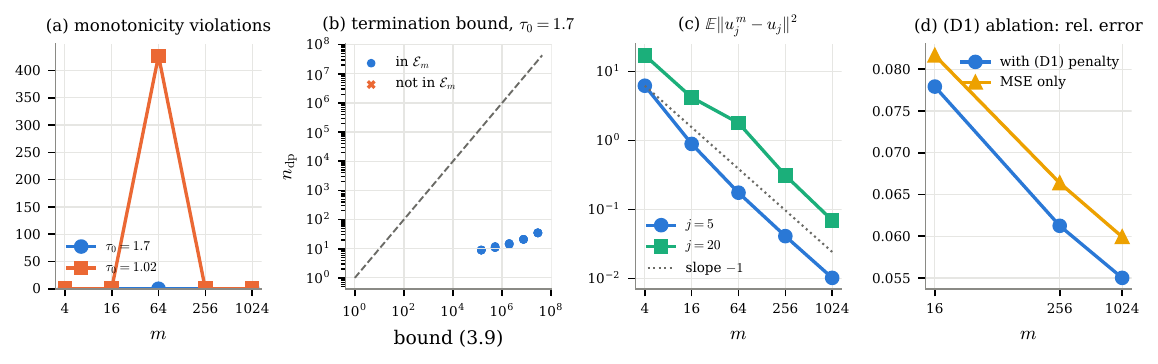}
\caption{Deblurring: (a) number of indices $j<n_{\rm dp}$ at which the error increases, summed over the realizations. (b) stopping index versus the bound \eqref{eq:n_star_bound} for the theory-compliant parameters. (c) $\mathbb E\|u_j^m-u_j\|^2$ for fixed $j$. (d) relative error of \texttt{SDIR} with the learned denoiser trained with and without the monotonicity penalty.}
\label{fig:verify}
\end{figure}

The parameters of Table~\ref{tab:setup} were tuned for accuracy and lie outside the range covered by the analysis. Neither denoiser satisfies (D2), and the weights $\alpha_n$ are not summable, so that neither Theorem~\ref{thm: non noisy} nor Theorem~\ref{thm:inexact_main} applies directly. Moreover, $\mathcal C_D>0$ would require $\vartheta>10$ for deblurring, and the second condition in the definition \eqref{eqn:event} of $\mathcal E_m$ then fails in every run (Appendix~\ref{ssec:num_check}). To test the theory where it applies, we rerun the deblurring experiment with $\gamma_0=0.25$, $\nu_0=0.1$, $\nu_1=0.2$ and $\tau_0=1.7$, for which $\mathcal C_D>0$ with $\vartheta=1.51$. With these parameters, $\mathcal E_m$ occurs in every run, and Figure~\ref{fig:verify} confirms the predictions of the analysis. Firstly, the error decreases monotonically in every run, as stated in Lemma~\ref{lem:dDDIR_monotonicity} (panel (a)). Furthermore, the stopping index satisfies the bound of Theorem~\ref{thm:dDDIR_termination}, which is, however, pessimistic by several orders of magnitude, and (b) the MSE $\mathbb E\left[\|u_j^m-u_j\|^2\right]$ decays approximately like $m^{-1}$ (c). 
    
    The price of the certified setting is a larger error, e.g.\ $0.0640$ instead of $0.0550$ at $m=1024$ (Table~\ref{tab:compliant}). Panel (d) shows that the learned denoiser trained without the monotonicity penalty gives a larger error for every $m$, e.g.\ $0.0599$ instead of $0.0550$ at $m=1024$, which indicates that (D1) matters in practice. For phase retrieval, the summable choices $s\in\{1.1,1.5\}$, which are covered by Theorem~\ref{thm:inexact_main}, terminate in all runs, with somewhat larger errors than $s=0.5$ ($0.095$ and $0.103$ instead of $0.078$ at $m=1024$). Further details are given in Appendix~\ref{ssec:num_verify}.

\section{Conclusion}
\label{sec:conc}
We proposed \texttt{SDIR}, a denoiser-driven iterative regularization method for nonlinear inverse problems with repeated measurements. The method combines averaging of the data, an explicit denoising step whose weight is coupled to the residual, and a statistical discrepancy principle that requires no knowledge of the noise level. The analysis requires only that the residual of the denoiser be monotone, i.e.\ that the denoiser be pseudo-contractive. Differentiability, symmetry of the Jacobian and contractivity are not needed. For forward operators satisfying the TCC with $\kappa<1$, we proved monotonicity and finite termination on an event of probability tending to one, pathwise and mean-square stability, and convergence of the stopped iterate in probability and in $L^p$ for every $p$. With summable denoiser weights, the fixed-point property of the exact solution can be dropped. In numerical experiments on image deblurring, phaseless tomography and an eikonal problem, \texttt{SDIR} performed as well as \texttt{DDIR} with the exact noise level, clearly improved on \texttt{DDIR} with a single measurement, and reached the accuracy of fixed-weight denoiser methods with far fewer iterations. We also verified our theoretical findings through Figure \ref{fig:verify}.

Several directions remain open. First, convergence rates under source conditions such as
\(u^\dagger - u_0 = \big(\mathcal{G}'(u^\dagger)^*\mathcal{G}'(u^\dagger)\big)^\theta w, \quad \|w\| \leq \rho,
\)
would give guidance for the choice of the parameters. Second, the gap between the tolerance required by the theory and the one preferred in practice (Appendix~\ref{ssec:num_check}) calls for sharper, concentration-based bounds on the event $\mathcal E_m$ for sub-Gaussian noise. Third, it would be of interest to extend the analysis to correlated noise, to white noise in infinite-dimensional data spaces~\cite{HJB23,LHLR24}, and to heuristic stopping rules for a single measurement~\cite{BG26,BMG24}. Finally, a sharper characterization of the role of the denoiser as a selection criterion among the solutions remains a useful open problem.

\appendix

\section{Discussion of the assumptions}\label{ssec:assumptions}
Table~\ref{tab:assumptions} summarises where each assumption is used, and gives examples and non-examples. We comment on the assumptions individually.

\begin{table}[t]
\centering\scriptsize\setlength{\tabcolsep}{3pt}
\caption{Role of the assumptions, with examples and non-examples.}
\label{tab:assumptions}
\begin{tabular}{L{2.0cm}L{3.0cm}L{3.5cm}L{2.9cm}}\toprule
Assumption & Used in & Satisfied by & Fails for \\ \midrule
Assumption~\ref{assump:iid} & \eqref{eqn:eta_estimate}, consistency of $z_m$, Chebyshev bounds & Gaussian, uniform or centred Poisson noise on a discretised data space & white noise in infinite-dimensional $V$, drift or bias between repeats, Cauchy noise \\
(T1)--(T3) & $\mathbb P(\mathcal E_m)\to1$, vanishing threshold, Theorem~\ref{thm: non noisy} & $\tau_0\log(m+1)$, $\tau_0m^{1/4}$, $\tau_0(1+\log m)^{0.1}$ & constant $\tau$ (only $\liminf\mathbb P(\mathcal E_m)\ge1-4\vartheta^2/\tau^2$) \\
(D1) & term II in Lemmas~\ref{lem:dDDIR_monotonicity}, \ref{lemma: monotonicity for exact data} & proximal maps of convex functionals, averaged maps, $I-\nabla g$ with $g$ convex, MMSE denoiser for a log-concave prior, $I+S$ with $S$ skew & hard thresholding, MMSE denoiser for a multimodal prior, unconstrained CNNs \\
(D2) & $\Psi_\alpha(u^\dagger)=0$ in Lemma~\ref{lem:dDDIR_monotonicity} & TV prox for constant $u^\dagger$ only & all three experiments, removable (Section~\ref{ssec:inexact}) \\
(D3) & Lemma~\ref{lem:one_step} & automatic for $p_c<1$, CNNs with continuous activations & $u\mapsto u-t\,\mathrm{sign}(u)$ ($p_c=1$) \\
(A1)--(A3) & invariance of $\mathcal B_\wp(u^\dagger)$, term I, Cauchy argument & linear $\mathcal G$ ($\kappa=0$), parameter identification~\cite{HNS95}, phase retrieval locally & eikonal map at crossing rays, phase retrieval where $\mathcal G_cu^\dagger$ vanishes \\
(A4) & safeguard, measurability & every $\mathcal G$ with $\operatorname{dom}(\mathcal G)=U$ & --- \\
\bottomrule\end{tabular}
\end{table}

\begin{remark}[Noise]\label{rem:ass_noise}
Assumption~\ref{assump:iid} requires only unbiasedness, independence and finite variance, no distributional assumption (such as Gaussianity) is made. Independence is used only through \eqref{eqn:eta_estimate} and the law of large numbers, so uncorrelated measurements suffice for \eqref{eqn:eta_estimate}. The assumption $\sigma^2<\infty$ excludes white noise in an infinite-dimensional data space, for which $\mathbb E\left[\|\eta\|^2\right]=\infty$. Such noise can be treated through a discretization of the data space as in~\cite{HJB23} or through embedding operators as in~\cite{LHLR24}. Systematic errors that do not average out, such as a drift between repetitions, violate unbiasedness and are not covered.
\end{remark}

\begin{remark}[Tolerance and budget]\label{rem:ass_tau}
Condition (T1) makes the Chebyshev term $4\vartheta^2/\tau_m^2$ in \eqref{eq:Gamma_c_bound} vanish, and (T2) makes the discrepancy threshold $\tau_mz_m/\sqrt m$ vanish. For a fixed tolerance $\tau$, \eqref{eq:Gamma_c_bound} still gives $\liminf_m\mathbb P(\mathcal E_m)\ge1-4\vartheta^2/\tau^2$ (Remark~\ref{rem:prob_event}). For high-dimensional data and noise with independent sub-Gaussian entries, $\sqrt m\,\|\bar\eta^m\|/\sigma$ concentrates around $1$, and a fixed $\tau>\vartheta(1+\varepsilon)$ then yields an exponentially small probability of $\mathcal E_m^c$ in the data dimension (we do not pursue this here). Condition (T3) is needed only to apply the stability results for every fixed iteration index.
\end{remark}

\begin{remark}[Pseudo-contractivity]\label{rem:ass_D1}
By Lemma~\ref{lem:relaxed_denoiser}, (D1) is equivalent to 
\begin{equation}\label{eq:T_cocoercive}
\langle\Psi(u)-\Psi(\tilde u),u-\tilde u\rangle\ge\frac{1-p_c}{2}\|\Psi(u)-\Psi(\tilde u)\|^2,  
\end{equation} so for $p_c=1$ it states exactly that the residual $\Psi=I-D$ is monotone. For a continuously differentiable $D$ on an open convex set, monotonicity of $\Psi$ is equivalent to $\mathrm{sym}\,J_D(u)\preceq I$ for all $u$, where $\mathrm{sym}\,J=\frac12(J+J^\top)$. The skew-symmetric part of $J_D$ is unrestricted, so $D$ may be expansive. Examples:
\begin{itemize}
\item Proximal maps $D=\mathrm{prox}_{g}$ of proper, convex, lower semicontinuous functionals $g$ (e.g.\ total variation, $\ell^1$ soft thresholding) are firmly non-expansive, hence (D1) holds with $p_c=0$.
\item Every non-expansive or averaged map satisfies (D1) with $p_c=0$.
\item Gradient-step denoisers $D=I-\nabla g$~\cite{HLP22} satisfy (D1) with $p_c=1$ whenever $g$ is convex and differentiable, e.g.\ for input-convex networks.
\item For a linear map $D=I+S$ with $S$ skew-symmetric, $\Psi=-S$ satisfies $\langle\Psi z,z\rangle=0$, and $\|Dz\|^2=\|z\|^2+\|\Psi z\|^2$. Hence (D1) holds with $p_c=1$, although $\|D\|=(1+\|S\|^2)^{1/2}>1$.
\item Learned denoisers can be trained to satisfy (D1) approximately~\cite{WCL24}, see Section~\ref{ssec:num_denoiser}.
\end{itemize}
Non-examples are hard thresholding $D(u)=u\,\mathbbm 1_{\{|u|>t\}}$, whose residual drops from $t$ to $0$ at $u=t$, the MMSE denoiser for a multimodal prior, and unconstrained CNNs, which carry no guarantee.

The proofs use (D1) only in the form $\langle\Psi(u),u-\bar u\rangle\ge0$ for $u\in\mathcal B_{2\wp}(u_0)$ and $\bar u\in\mathcal S_D$, except in Section~\ref{ssec:inexact}. All results of Sections~\ref{ssec:monotone}--\ref{ssec:stability} therefore remain valid if (D1) is replaced by the weaker condition that $D$ be hemicontractive with respect to $\mathcal S_D$, i.e.,
\begin{equation}\label{eq:hemicontractive}
\|D(u)-\bar u\|^2 \le \|u-\bar u\|^2 + \|u-D(u)\|^2 \qquad \forall\, u\in \mathcal B_{2\wp}(u_0),\ \bar u\in\mathcal S_D,
\end{equation}
which, after expanding $\|D(u)-\bar u\|^2=\|u-\bar u-\Psi(u)\|^2$, is equivalent to $\langle\Psi(u),u-\bar u\rangle\ge0$. This is the endpoint of the demicontractivity condition used in~\cite{CEM21}. We keep (D1) as the main assumption since it can be checked locally through the Jacobian.
\end{remark}

\begin{remark}[Fixed-point property (D2) and continuity (D3)]\label{rem:ass_D2}
Assumption (D2) states that the denoiser does not alter the exact solution. It holds for the TV proximal map only if $u^\dagger$ is constant, and learned denoisers satisfy it only approximately. In Section~\ref{ssec:inexact} we show that (D2) can be replaced by a quantitative bound on $\|u^\dagger-D(u^\dagger)\|$ when $\sum_n\alpha_n<\infty$. Assumption (D3) is used only for the continuity of one iteration step (Lemma~\ref{lem:one_step}). It is automatic for $p_c<1$ (Proposition~\ref{lem:Dk-delta-contract}). For $p_c=1$ it is a genuine assumption as $D(u)=u-t\,\mathrm{sign}(u)$ on $\mathbb R$ has the monotone residual $t\,\mathrm{sign}(u)$ but is discontinuous at $0$.
\end{remark}

\begin{remark}[Forward operator (A1)--(A4)]\label{rem:ass_A}
Assumptions (A1)--(A3) are standard for the local convergence of iterative methods for nonlinear problems~\cite{HNS95,KNS08,BGJJ26}. For linear $\mathcal G$, the TCC holds with $\kappa=0$. We note that only $\kappa<1$ is needed, whereas the classical analysis of the Landweber iteration requires $\kappa<1/2$~\cite{HNS95}. For the phase retrieval operator $\mathcal G_p(u)=(\mathcal G_cu)^{\odot2}$ of Section~\ref{ssec:phase}, with rows $a_i$ of $\mathcal G_c$, one computes entrywise
\[
\mathcal G_p(u)-\mathcal G_p(\tilde u)-\mathcal G_p'(\tilde u)(u-\tilde u)=\big(\mathcal G_c(u-\tilde u)\big)^{\odot2},\qquad
\mathcal G_p(u)-\mathcal G_p(\tilde u)=\mathcal G_c(u-\tilde u)\odot\mathcal G_c(u+\tilde u).
\]
Hence the TCC holds with constant $\kappa$ on every set on which $|\langle a_i,u-\tilde u\rangle|\le\kappa|\langle a_i,u+\tilde u\rangle|$ for all $i$. On the ball $\mathcal B_\rho(u^\dagger)$ this is the case if $\rho\le\kappa\min_i|\langle a_i,u^\dagger\rangle|/((1+\kappa)\|a_i\|)$, which requires $\langle a_i,u^\dagger\rangle\neq0$ for all $i$. Rows corresponding to rays that miss the object violate this condition. For the eikonal problem, the travel-time map is not Fr\'echet differentiable where characteristics cross, and the TCC is not known. Assumption (A4) holds whenever $\operatorname{dom}(\mathcal G)=U$, as in all our examples. In contrast to a global growth condition, it imposes no restriction on $\mathcal G$ outside $\mathcal B_{2\wp}(u_0)$.
\end{remark}

\begin{remark}[The condition $\mathcal C_D>0$]
Condition \eqref{eq:C_DDIR} is a design rule for the step-size constants. It holds if $\gamma_0$ and $\nu_0\nu_1$ are small compared with $\gamma$ and $\vartheta$ is large enough. For example, for $\kappa=0$, $\gamma_0=c_0/B_{\mathcal G}$, $\gamma_1\ge\gamma_0/B_{\mathcal G}$ and $\nu_0=c_\nu/B_{\mathcal G}^2$, it reads $(1-1/\vartheta)c_0>c_0^2+c_\nu\nu_1$. Since $\vartheta$ enters the event $\mathcal E_m$, smaller step constants allow a smaller $\vartheta$ and thus a smaller tolerance $\tau_m$, see Section~\ref{ssec:num_check}.
\end{remark}

\section{Auxiliary results and proofs for Section~\ref{sec:theory}}\label{sec:proofs}
\subsection{Auxiliary results}\label{ssec:aux}
\begin{lem}\label{lem:prob_event}
Let Assumption~\ref{assump:iid} hold and let $\tau_m\to\infty$ as $m \to \infty$. Then, for all $m\ge2$,
\begin{equation}\label{eqn:l.A1}
  \mathbb P(\mathcal E_m^c) \le \mathbb P\Big(|z_m^2-\sigma^2|>\tfrac{\sigma^2}{2}\Big)
  + \frac{4\vartheta^2}{\tau_m^2},
\end{equation}
and both terms on the right-hand side tend to zero. In particular,
$\mathbb P(\mathcal E_m)\to1$ as $m\to\infty$.
\end{lem}

\begin{proof}
Let $\mathcal A_m:=\{|z_m^2-\sigma^2|\le\sigma^2/2\}$. Since $z_m,\sigma\ge0$,
\[
  |z_m-\sigma|=\frac{|z_m^2-\sigma^2|}{z_m+\sigma}\le\frac{|z_m^2-\sigma^2|}{\sigma}
  \le\frac{\sigma}{2}\qquad\text{on } \mathcal A_m .
\]
In particular, $z_m\ge\sigma/2$ on $\mathcal A_m$, and therefore
$\mathcal A_m\cap\{\|\bar\eta^m\|\le\tau_m\sigma/(2\vartheta\sqrt m)\}\subseteq\mathcal E_m$.
Taking complements and applying Chebyshev's inequality together with
\eqref{eqn:eta_estimate} gives
\[
  \mathbb P(\mathcal E_m^c)\le\mathbb P(\mathcal A_m^c)
  +\mathbb P\Big(\|\bar\eta^m\|>\frac{\tau_m\sigma}{2\vartheta\sqrt m}\Big)
  \le\mathbb P(\mathcal A_m^c)+\frac{4\vartheta^2m}{\tau_m^2\sigma^2}\,\mathbb E\big[\|\bar\eta^m\|^2\big]
  =\mathbb P(\mathcal A_m^c)+\frac{4\vartheta^2}{\tau_m^2},
\]
which is \eqref{eqn:l.A1}. To show consistency of $z_m$, write
\[
  z_m^2=\frac{1}{m-1}\sum_{i=1}^m\|\eta_i-\bar\eta^m\|^2
  =\frac{m}{m-1}\Big(\frac1m\sum_{i=1}^m\|\eta_i\|^2-\|\bar\eta^m\|^2\Big).
\]
The real-valued random variables $\|\eta_i\|^2$ are i.i.d. with mean $\sigma^2<\infty$, so $$\frac1m\sum_{i=1}^m\|\eta_i\|^2\to\sigma^2$$ almost surely by the strong law of large numbers. Moreover, by \eqref{eqn:eta_estimate} and Markov's inequality,
$\mathbb P(\|\bar\eta^m\|^2>t)\le\sigma^2/(mt)$ for every $t>0$, so
$\|\bar\eta^m\|^2\to0$ in probability. Since $m/(m-1)\to1$, it follows that
$z_m^2\to\sigma^2$ in probability, and hence $\mathbb P(\mathcal A_m^c)\to0$. Together with $\tau_m\to\infty$, the right-hand side of \eqref{eqn:l.A1} tends to zero.
\end{proof}

\begin{remark}\label{rem:prob_event}
If, in addition, $\mathbb E\left[\|v_1-v\|^4\right]<\infty$, then Chebyshev's inequality applied to
$\frac1m\sum_i\|\eta_i\|^2$ yields $\mathbb P(\mathcal A_m^c)=\mathcal O(1/m)$, and hence
$\mathbb P(\mathcal E_m^c)=\mathcal O(1/m+\tau_m^{-2})$. For a fixed
tolerance $\tau_m\equiv\tau$, the bound \eqref{eqn:l.A1} still gives
$$\liminf_{m\to\infty}\mathbb P(\mathcal E_m)\ge1-4\vartheta^2/\tau^2.$$
\end{remark}

\begin{proposition}\label{lem:Dk-delta-contract}
Let (D1) and (D3) hold and let $\alpha\in(0,1)$.
\begin{enumerate}
 \item[(a)] $\Psi_\alpha$ is continuous on $\mathcal B_{2\wp}(u_0)$. In particular, if
 $w_l\to w$ in $\mathcal B_{2\wp}(u_0)$, then $\Psi_\alpha(w_l)\to\Psi_\alpha(w)$ and
 $\|\Psi_\alpha(w_l)\|\to\|\Psi_\alpha(w)\|$.
 \item[(b)] If $D$ is strictly pseudo-contractive with $p_c\in[0,1)$, then (D3) holds automatically, and
 \begin{equation}\label{eqn:psi-continuity}
     \|\Psi_\alpha(u)-\Psi_\alpha(\tilde u)\|\le\frac{2\alpha}{1-p_c}\|u-\tilde u\|
     \qquad\text{for all } u,\tilde u\in\mathcal B_{2\wp}(u_0).
 \end{equation}
 If, moreover, (D2) holds, then $M_D:=\sup_{u\in\mathcal B_\wp(u^\dagger)}\|u-D(u)\|\le\frac{2\wp}{1-p_c}$.
\end{enumerate}
\end{proposition}
\begin{proof}
(a) By the definition of $\Psi_\alpha$,
\begin{align*}
   \|\Psi_\alpha(w_l)-\Psi_\alpha(w)\|
 & = \alpha\big\|(w_l-w)-(D(w_l)-D(w))\big\| \\
 & \le \alpha\big(\|w_l-w\|+\|D(w_l)-D(w)\|\big)\to 0 \quad \text{by (D3),} 
\end{align*}
and
$\big|\|\Psi_\alpha(w_l)\|-\|\Psi_\alpha(w)\|\big|\le\|\Psi_\alpha(w_l)-\Psi_\alpha(w)\|$.

(b) By \eqref{eq:T_cocoercive} and the Cauchy--Schwarz inequality,
$$\frac{1-p_c}{2}\|\Psi(u)-\Psi(\tilde u)\|^2\le\|\Psi(u)-\Psi(\tilde u)\|\,\|u-\tilde u\|,$$ so
$\|\Psi(u)-\Psi(\tilde u)\|\le\frac{2}{1-p_c}\|u-\tilde u\|$. Multiplying by $\alpha$ gives \eqref{eqn:psi-continuity}, which implies continuity of $\Psi$ and hence of $D=I-\Psi$. Taking $\tilde u=u^\dagger\in\mathrm{Fix}(D)$ gives
$\|u-D(u)\|\le\frac{2}{1-p_c}\|u-u^\dagger\|\le\frac{2\wp}{1-p_c}$ for
$u\in\mathcal B_\wp(u^\dagger)$.
\end{proof}

\begin{proposition}\label{prop:stationary_DDIR}
Let $\{u_n\}_{n\ge0}$ be the iterates of Algorithm~\ref{alg:exactdata} with step sizes satisfying (S3), and suppose
that $\mathcal G(u_{\tilde n})=v$ for some $\tilde n\in\mathbb N_0$. Then
$u_n=u_{\tilde n}$ and $\mathcal G(u_n)=v$ for every $n\ge \tilde n$. Consequently, $\lim_{n\to\infty}u_n=u_{\tilde n}$. Under the assumptions of Theorem~\ref{Convergence for exact data} this limit is $\hat u$, and if $u^\dagger$ is the only solution of $\mathcal G(u)=v$ in $\mathcal B_\wp(u^\dagger)$, then $u_{\tilde n}=u^\dagger$.
\end{proposition}
\begin{proof}
We argue by induction on $n\ge \tilde n$. Suppose that $u_n=u_{\tilde n}$, so that $r_n=\mathcal G(u_n)-v=0$. Then the data term in \eqref{eq:exact_iter} vanishes, and (S3) gives
$\lambda_n\|\Psi_{\alpha_n}(u_n)\| \le \nu_0\|r_n\|^2 = 0$, so the denoiser term vanishes as well. Hence $u_{n+1}=u_n=u_{\tilde n}$. The sequence is eventually constant, and the remaining assertions follow from Theorem~\ref{Convergence for exact data}.
\end{proof}

\begin{lem}
\label{lem:noearlystop}
Let the assumptions of Lemma~\ref{lem:L2_stability} and conditions (T2)--(T3) hold. Moreover, let $j\in\mathbb N_0$ be fixed with $\mathcal G(u_j)\neq v$. Then
$\lim_{m\to\infty}\mathbb P(n_{\mathrm{dp}}=j)=0$.
\end{lem}

\begin{proof}
Set $c_j:=\|\mathcal G(u_j)-v\|>0$. For all large $m$ we have $N_{\max}(m)>j$, so
$n_{\mathrm{dp}}=j$ can only occur through one of the two conditions in \eqref{eq:seq_dp}. If the safeguard condition holds at $n=j$, then $n_R^m=j<j+1$, and $\mathbb P(n_R^m<j+1)\to0$ by Lemma~\ref{lem:L2_stability}. If the discrepancy criterion holds at $n=j$, then, since $j=n_{\mathrm{dp}}\le n_R^m$, we have $u_j^m=\tilde u_j^m$, and the triangle inequality gives
\[
  c_j\le S_m:=\|\mathcal G(u_j)-\mathcal G(\tilde u_j^m)\|+\tfrac{\tau_m}{\sqrt m}z_m+\|\bar v^m-v\| .
\]
Hence $\mathbb P(n_{\mathrm{dp}}=j)\le\mathbb P(n_R^m<j+1)+\mathbb P(S_m\ge c_j)$, and it suffices to show that $S_m\to0$ in probability. By Lemma~\ref{lem:L2_stability}, $\tilde u_j^m\to u_j$ in probability, and since
 $\mathcal G$ is continuous at $u_j$ by (A2), the first summand tends to zero in
 probability. Since $\mathbb E[z_m]\le\mathbb E[z_m^2]^{1/2}=\sigma$, Markov's inequality and
 (T2) give
$\mathbb P\big(\tfrac{\tau_m}{\sqrt m}z_m\ge\varepsilon\big)
\le\frac{\tau_m\sigma}{\varepsilon\sqrt m}\to0$.
Finally, $\mathbb E\|\bar v^m-v\|\le\sigma/\sqrt m$ and Markov's inequality give
$\mathbb P(\|\bar v^m-v\|\ge\varepsilon)\le\frac{\sigma}{\varepsilon\sqrt m}\to0$.
\end{proof}

\begin{remark}\label{rem:main_prob}
\begin{enumerate}
 \item[(i)] Condition (T1) is used only
 to obtain $\mathbb P(\mathcal E_m)\to1$, and (T2) ensures that the discrepancy threshold vanishes, which is needed in Lemma~\ref{lem:noearlystop}. Condition (T3) allows the stability results to be applied at every fixed index. The budget may grow arbitrarily slowly, in particular, $N_{\max}(m)=m$ satisfies both (T3) and the condition in Theorem~\ref{thm:dDDIR_termination}.
 \item[(ii)] By \eqref{eq:n_star_bound}, on
 $\mathcal E_m$ the stopping index satisfies
 $n_{\mathrm{dp}}=\mathcal O(m/\tau_m^2)$, and hence $n_{\mathrm{dp}}/m\to0$ under (T1).
\end{enumerate}
\end{remark}

\subsection{Proofs deferred from Section~\ref{sec:theory}}\label{ssec:proofs_omitted}
\subsubsection{Proof of Theorem~\ref{Convergence for exact data}}
\begin{proof}
Set $g_n:=u_n-u^\dagger$. If $r_{\tilde n}=0$ for some $\tilde n$, then the sequence is constant from $\tilde n$ on by Proposition~\ref{prop:stationary_DDIR}, and there is nothing to prove. We therefore assume $r_n\neq0$ for all $n$.

By Lemma~\ref{lemma: monotonicity for exact data}, $\{\|g_n\|\}$ is non-increasing, hence $\|g_n\|\to\varepsilon_*\ge0$, and $\|g_n\|\le\wp$ for all $n$.
Fix $n\le l$ and choose $k_*\in\{n,\dots,l\}$ such that
\begin{equation}\label{rn rp ineq}
  \|r_{k_*}\|\le\|r_k\| \qquad \forall\, n\le k\le l .
\end{equation}
By the triangle inequality,
\begin{equation}\label{xk triangular}
  \|g_l-g_n\| \le \|g_l-g_{k_*}\| + \|g_{k_*}-g_n\| ,
\end{equation}
and expanding the squares gives
\begin{align}
  \|g_l-g_{k_*}\|^2 &= 2\langle g_{k_*}-g_l,\,g_{k_*}\rangle + \|g_l\|^2-\|g_{k_*}\|^2, \label{xl_xn}\\
  \|g_{k_*}-g_n\|^2 &= 2\langle g_{k_*}-g_n,\,g_{k_*}\rangle + \|g_n\|^2-\|g_{k_*}\|^2. \label{xn_xm}
\end{align}
Since $\|g_n\|\to\varepsilon_*$, the norm differences in the right hand side of \eqref{xl_xn}--\eqref{xn_xm} tend to $0$ as $n\to\infty$, uniformly in $l\ge n$. It remains to show that the two inner products tend to $0$.
With $h_j:=\mu_j\mathcal G'(u_j)^*r_j+\lambda_j\Psi_{\alpha_j}(u_j)$ we have $g_{j+1}=g_j-h_j$, so that
$g_{k_*}-g_l=\sum_{j=k_*}^{l-1}h_j$ and $g_{k_*}-g_n=-\sum_{j=n}^{k_*-1}h_j$. Hence
\begin{equation}\label{eq:both_inner}
  |\langle g_{k_*}-g_l,g_{k_*}\rangle| + |\langle g_{k_*}-g_n,g_{k_*}\rangle|
  \le \sum_{j=n}^{l-1}\mu_j|\langle r_j,\mathcal{G}'(u_j)g_{k_*}\rangle|+ \sum_{j=n}^{l-1}\lambda_j|\langle \Psi_{\alpha_j}(u_j),g_{k_*}\rangle|.
\end{equation}
The TCC implies
$\|\mathcal G'(u)(\tilde u-u)\|\le(1+\kappa)\|\mathcal G(u)-\mathcal G(\tilde u)\|$ for $u,\tilde u\in\mathcal B_{2\wp}(u_0)$.
Using $\mathcal G(u^\dagger)=v$, the decomposition
$\mathcal G'(u_j)(u_{k_*}-u^\dagger)=\mathcal G'(u_j)(u_j-u^\dagger)-\mathcal G'(u_j)(u_j-u_{k_*})$,
the bound $\mu_j\le\gamma_1$ and \eqref{rn rp ineq}, we obtain
\[
  \mu_j|\langle r_j,\mathcal G'(u_j)g_{k_*}\rangle|
  \le \gamma_1(1+\kappa)\|r_j\|\big(\|r_j\|+\|r_j\|+\|r_{k_*}\|\big)
  \le 3\gamma_1(1+\kappa)\|r_j\|^2 .
\]
For the denoiser term, the Cauchy--Schwarz inequality, (S3) and $\|g_{k_*}\|\le\wp$ give
\[
  \lambda_j|\langle\Psi_{\alpha_j}(u_j),g_{k_*}\rangle|
  \le \lambda_j\|\Psi_{\alpha_j}(u_j)\|\,\|g_{k_*}\| \le \wp\nu_0\|r_j\|^2 .
\]
Inserting both bounds into \eqref{eq:both_inner} gives
\begin{equation}\label{eqn:z_m x_l_in_terms_of_residual}
  |\langle g_{k_*}-g_l,g_{k_*}\rangle| + |\langle g_{k_*}-g_n,g_{k_*}\rangle|
  \le \big(3\gamma_1(1+\kappa)+\wp\nu_0\big)\sum_{j=n}^{\infty}\|r_j\|^2
  \to  0
\end{equation}
as $n\to\infty$, by \eqref{sum for non noisy case}. By \eqref{xk triangular}--\eqref{eqn:z_m x_l_in_terms_of_residual}, $\sup_{l\ge n}\|g_l-g_n\|\to0$, so $\{u_n\}$ is a Cauchy sequence and converges to some $\hat u$.
Since $\|r_n\|\to0$ and $\mathcal G$ is continuous, $\mathcal G(\hat u)=v$. Moreover,
$\|\hat u-u^\dagger\|=\lim_n\|g_n\|\le\|g_0\|<\wp$, so $\hat u\in\mathcal S$. Under the uniqueness assumption, this forces $\hat u=u^\dagger$.
\end{proof}

\subsubsection{Proof of Lemma~\ref{lem:one_step}}
\begin{proof}
Define
\begin{align*}
  r_l &:= \mathcal G(u_l)-w_l,\qquad r := \mathcal G(u)-v,\qquad
g_l := \mathcal G'(u_l)^*r_l,  \\
 g &:= \mathcal G'(u)^*r,\qquad
\psi_l := \Psi_\alpha(u_l),\qquad \psi := \Psi_\alpha(u),
\end{align*}
and $\mu_l := \mu(u_l,w_l)$, $\mu := \mu(u,v)$, $\lambda_l := \lambda_\alpha(u_l,w_l)$, $\lambda := \lambda_\alpha(u,v)$.
By (A2), $r_l\to r$ and by (A3),
\begin{align*}
   \|g_l-g\| &\le \|\mathcal G'(u_l)\|\,\|r_l-r\| + \|\mathcal G'(u_l)-\mathcal G'(u)\|\,\|r\| \\
  &\le B_{\mathcal G}\|r_l-r\| + \|\mathcal G'(u_l)-\mathcal G'(u)\|\,\|r\| \to 0 , 
\end{align*}
and $\psi_l\to\psi$ by Proposition~\ref{lem:Dk-delta-contract}(a).

\emph{Data term.} If $r=0$, then $g=0$ and
$\|\mu_l g_l-\mu g\| = \mu_l\|g_l\| \le \gamma_1\|g_l\| \to 0$.
If $r\neq0$, the TCC for the pair $(u^\dagger,u)$ and $\mathcal G(u^\dagger)=v$ give
\[
 \langle g,\,u-u^\dagger\rangle
 = \|r\|^2 + \big\langle r,\;\mathcal G'(u)(u-u^\dagger)-\big(\mathcal G(u)-\mathcal G(u^\dagger)\big)\big\rangle
 \ge (1-\kappa)\|r\|^2>0 .
\]
Hence $g\neq0$, and $g_l\neq0$ for all large $l$. Then $\mu_l$ and $\mu$ are given by the first expression in \eqref{eq:stepsizes_explicit} or by $\gamma_1$, and $\mu_l\to\mu$ by continuity of the quotient and of the minimum. Therefore
$\|\mu_l g_l-\mu g\| \le \mu_l\|g_l-g\| + |\mu_l-\mu|\,\|g\| \to 0$.

\emph{Denoiser term.} If $\psi=0$, then $\lambda\psi=0$ and, by (S4),
$\|\lambda_l \psi_l-\lambda \psi\| = \lambda_l\|\psi_l\| \le \nu_2\|\psi_l\| \to 0$.
If $\psi\neq0$, then $\psi_l\neq0$ for all large $l$, and $\lambda_l\to\lambda$ since all three entries of the minimum in \eqref{eq:stepsizes_explicit} depend continuously on $(r_l,\psi_l)$ where $\psi_l\neq0$. Hence
$\|\lambda_l \psi_l-\lambda \psi\| \le \lambda_l\|\psi_l-\psi\| + |\lambda_l-\lambda|\,\|\psi\| \to 0$.
Finally,
$\|\Phi_\alpha(u_l,w_l)-\Phi_\alpha(u,v)\|
  \le \|u_l-u\| + \|\mu_l g_l-\mu g\| + \|\lambda_l \psi_l-\lambda \psi\|\to0$.
  Combining these two conclusion gives the desired result.
\end{proof}

\subsubsection{Proof of Lemma~\ref{lemma: stability}}
\begin{proof}
Write $\mathcal{B}:=\mathcal B_{2\wp}(u_0)$. By Lemma~\ref{lemma: monotonicity for exact data}, $\|u_n-u_0\|<2\wp$ for every $n\ge0$, hence
\begin{equation}\label{eq:rho_n}
  \rho_n:=2\wp-\|u_n-u_0\|>0 .
\end{equation}
For $n\ge 0$ let $(P_n)$ denote the statement: there exists $\delta_n>0$ such that
(a) $f_n$ is defined on $\mathcal B_{\delta_n}(v)$,
(b) $\|f_n(w)-u_0\|<2\wp$ for all $w\in\mathcal B_{\delta_n}(v)$, and
(c) $\lim_{w\to v} f_n(w)=u_n$. We prove the desired result using induction hypothesis. For the base case, note that $f_0\equiv u_0$, so $(P_0)$ holds with $\delta_0:=1$.
Now, assume $(P_n)$.
(a) For $w\in\mathcal B_{\delta_n}(v)$, $f_n(w)\in\mathcal{B}\subset\operatorname{dom}(\mathcal G)$ by (b) and (A1), so $f_{n+1}(w)=\Phi_{\alpha_n}(f_n(w),w)$ is defined.
(c) Let $\{w_l\}\subset \mathcal B_{\delta_n}(v)$ with $w_l\to v$, and set $u_l:=f_n(w_l)$. Then
$\{u_l\}\subset\mathcal{B}$, $u_l\to u_n$, and $u_n\in\mathcal{B}$.
Lemma~\ref{lem:one_step} with $\alpha=\alpha_n$ gives
$f_{n+1}(w_l)=\Phi_{\alpha_n}(u_l,w_l)\to\Phi_{\alpha_n}(u_n,v)=u_{n+1}$. Since $V$ is a metric space, sequential continuity at $v$ is continuity at $v$.
(b) By (c), there is $\delta_{n+1}\in(0,\delta_n]$ such that
$\|w-v\|\le\delta_{n+1}$ implies $\|f_{n+1}(w)-u_{n+1}\|<\rho_{n+1}$, and hence $\|f_{n+1}(w)-u_0\|<2\wp$ by \eqref{eq:rho_n}.
Thus $(P_{n+1})$ holds, and by induction $(P_n)$ holds for all $n\ge 0$.

\emph{Proof of (i).} If $w_l\to v$, then $w_l\in\mathcal B_{\delta_n}(v)$ for all large $l$, and $f_n(w_l)\to u_n$ by $(P_n)$(c). Take $w_l:=\bar v^{m_l}(\omega)$.

\emph{Proof of (ii).} By Assumption~\ref{assump:iid},
$\mathbb{E}\|v_1\|\le\|v\|+\sigma<\infty$, so $v_1$ is Bochner integrable, and the strong law of large numbers in separable Banach spaces~\cite{LT91} yields
$\bar v^m\to v$ almost surely. For $\omega\in\Omega_0$, apply (i) with $m_l:=l$.
\end{proof}

\section{Numerical experiment: eikonal equation}\label{sec:eikonal}
This section reports the third test problem, which arises in wave propagation and is a nonlinear problem whose solution is not determined by the data.

\subsection{Forward problem}
Given a slowness function $\mathfrak s=\exp(u)$ on $X=(0,1)^2$ and a source location $x_0 \in X$, the forward problem is to find the travel time $T$ satisfying
\begin{equation}\label{eq:eikonal}
\begin{cases}
\qquad |\nabla T(x)| &=\ \mathfrak s(x), \quad x \in X\setminus \{x_0\} , \\
 \  \qquad T(x_0) &=\ 0, \\
\nabla T(x) \cdot \nu(x) & \geq \ 0, \quad \quad \ x \in \partial X.
\end{cases}
\end{equation}
The solution $T(x)$ is the shortest travel time from $x_0$ to $x$, and the Soner boundary condition imposes that the wave propagates along the unit outward normal $\nu(x)$ on $\partial X$. The inverse problem is to determine $u$ from noisy travel times
\begin{equation}
\label{eq:func}
 v= \mathcal{O}(T) + \eta, \qquad \mathcal O(T) := \big(T(x_1),\dots,T(x_K)\big)^\top ,
\end{equation}
measured at $K=125$ randomly chosen grid points $x_1,\dots,x_K\in X$. Thus $\mathcal{G} = \mathcal O\circ \mathcal T$, where $\mathcal T$ denotes the solution operator $u\mapsto T$ of \eqref{eq:eikonal}.

We use a uniform $65\times65$ grid with mesh size $h=1/64$ and the source $x_0=(0.5,0.5)$. Equation \eqref{eq:eikonal} is solved by the first-order fast marching method~\cite{Set96}. In a disc of radius $0.08$ around the source, where the slowness is constant, the travel time is initialised by its exact value $|x-x_0|\,\mathfrak s(x_0)$, which reduces the error caused by the point source. The adjoint $\mathcal G'(u)^*$ is computed exactly by differentiating the local update formula of fast marching and traversing the grid points in reverse acceptance order. It passes an adjoint test against finite differences with relative error below $10^{-9}$.  The exact log-slowness $u^\dagger$ is $0$ in the background and has a slow inclusion (a disc with value $0.5$) and a fast inclusion (a square with value $-0.4$), see Figure~\ref{fig:recon_eikonal}.

To avoid an inverse crime, the data are generated with the same scheme on a twice finer grid ($129\times129$). The resulting model error is $\|\mathcal G(u^\dagger)-v_{\rm fine}\|/\|v_{\rm fine}\|=0.014$, which is larger than the noise level of the averaged data for $m\ge64$. Strictly speaking, (A1) then fails, since the averaged data do not converge to a point in the range of $\mathcal G$. For comparison, we also report results for data generated on the reconstruction grid, for which (A1) holds.

\subsection{Setup and results}
The noise model, the number of measurements, the tolerance \eqref{eq:num_tau} and the comparison methods are as in Section~\ref{ssec:num_setup}, with 10 noise realizations and $N_0=3000$. The denoiser is the proximal map of $w\,\mathrm{TV}$ with $w=0.1$ on the grid, $u_0=0$, and the parameters, selected on a separate noise realization, are $\gamma_0=0.5$, $\gamma_1=10$, $\nu_0=10$, $\nu_1=0.9$, $\nu_2=10$, $\alpha_0=0.9$, $s=1.1$, $\omega_{\rm RED}=0.003$ and $\beta=0.01$. Since $s>1$, the weights $\alpha_n$ are summable, and Theorem~\ref{thm:inexact_main} applies although (D2) fails. With $\nu_2=10$, the denoising step may exceed $\alpha_n\Psi(u_n^m)$ in the first iterations. On the tuning realization, $\nu_2=1$ gave considerably larger errors ($0.67$ instead of $0.60$ for $m=256$), and the slowly decaying choice $s=0.1$ stagnated at the budget. The TCC constant $\kappa$ of this problem is unknown, so the condition $\mathcal C_D>0$ cannot be checked.

\begin{figure}[t]
\centering
\includegraphics[width=1.0\textwidth]{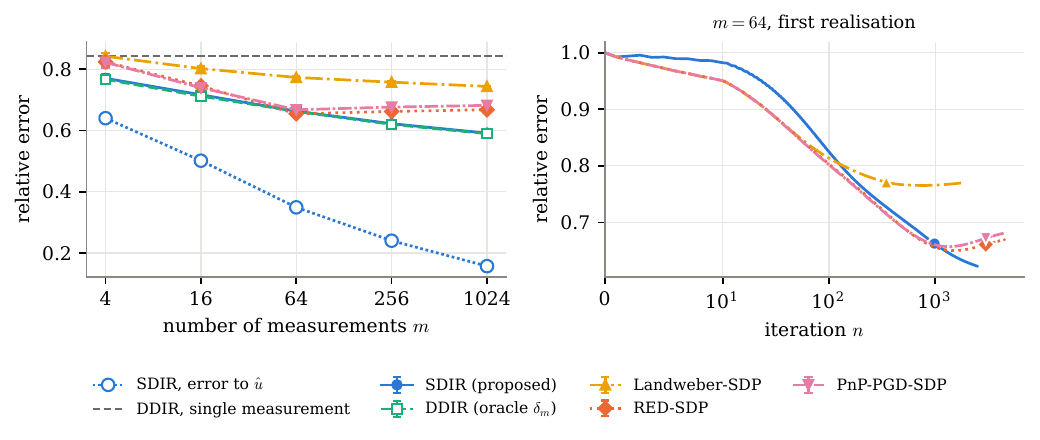}
\caption{Eikonal equation. Left: relative error at the stopping index versus $m$ (mean $\pm$ standard deviation), and relative error of \texttt{SDIR} to the exact-data limit $\hat u$ (dotted). Right: relative error versus the iteration index for $m=64$, continued for 1500 iterations beyond the stopping index.}
\label{fig:eikonal}
\end{figure}

\begin{figure}[t]
\centering
\includegraphics[width=1.0\textwidth]{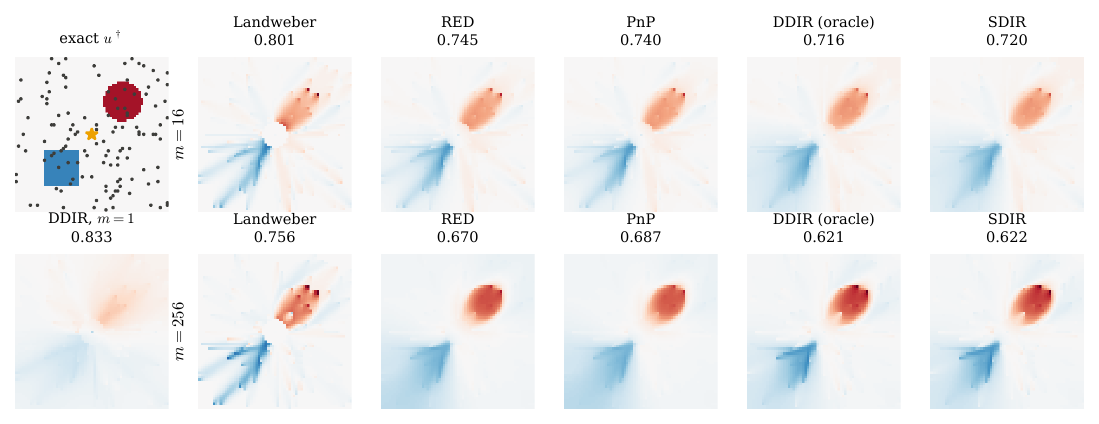}
\caption{Eikonal equation: exact log-slowness $u^\dagger$ with the source (star) and the
receivers (dots), and reconstructions for $m=16$ (top) and $m=256$ (bottom), first noise realisation. The colour
scale is $[-0.6,0.6]$ and the numbers are relative errors.}
\label{fig:recon_eikonal}
\end{figure}

Table~\ref{tab:eikonal} and Figure~\ref{fig:eikonal} report the relative errors. With data from the finer grid, the error of \texttt{SDIR} decreases from 0.770 to 0.591 as $m$ increases from $4$ to $1024$, and \texttt{SDIR} terminates by the discrepancy criterion in all runs. Despite the model error, the iteration reaches the discrepancy level, because the $125$ data can be fitted by many slowness functions. \texttt{DDIR} with the oracle noise level gives practically the same results, and \texttt{DDIR} with a single measurement attains 0.844. The denoiser improves considerably on Landweber-SDP (0.744 for $m=1024$), whose reconstructions show the typical ray artefacts emanating from the source (Figure~\ref{fig:recon_eikonal}). RED-SDP and PnP-PGD-SDP are competitive for $m\le64$, but for larger $m$ they are stopped by the budget and their errors increase slightly, since their fixed points carry a bias.
The error saturates well above zero. This is consistent with the theory: Theorem~\ref{thm:inexact_main} asserts convergence to the limit $\hat u$ of the exact-data iteration, and with a single source and $125$ receivers the travel times do not determine $u^\dagger$. Indeed, $\hat u$, computed by running Algorithm~\ref{alg:exactdata} for $3\cdot10^4$ iterations with exact data, satisfies $\|\hat u-u^\dagger\|/\|u^\dagger\|=0.543$. The relative error of \texttt{SDIR} with respect to $\hat u$ decreases from 0.640 to 0.157 (Table~\ref{tab:eikonal}), in agreement with Theorem~\ref{thm:inexact_main}. With data from the reconstruction grid, the errors are slightly smaller (0.570 for $m=1024$), so the model error has only a minor effect. The semi-convergence plot in Figure~\ref{fig:eikonal} (right) shows the same behaviour as in Section~\ref{ssec:num_semi}.

\begin{table}[t]
\centering\scriptsize\setlength{\tabcolsep}{3pt}
\caption{Eikonal equation (10 noise realisations). Upper part: mean relative error to $u^\dagger$ at the stopping index, with the mean stopping index in parentheses. Lower parts: relative error of \texttt{SDIR} to the exact-data limit $\hat u$, and to $u^\dagger$ for data generated on the reconstruction grid.}
\label{tab:eikonal}
\begin{tabular}{lccccc}\toprule
Method & $m=4$ & $m=16$ & $m=64$ & $m=256$ & $m=1024$ \\ \midrule
\multicolumn{6}{l}{relative error to $u^\dagger$, data from the finer grid (mean stopping index in parentheses)}\\ \midrule
\texttt{SDIR} & 0.770\,\tiny{(201)} & 0.716\,\tiny{(453)} & 0.663\,\tiny{(997)} & 0.622\,\tiny{(1847)} & 0.591\,\tiny{(3607)} \\
\texttt{DDIR} (oracle $\delta_m$) & \textbf{0.767}\,\tiny{(209)} & \textbf{0.712}\,\tiny{(487)} & 0.662\,\tiny{(1005)} & \textbf{0.620}\,\tiny{(1935)} & \textbf{0.590}\,\tiny{(3787)} \\
Landweber-SDP & 0.842\,\tiny{(70)} & 0.802\,\tiny{(159)} & 0.773\,\tiny{(351)} & 0.757\,\tiny{(637)} & 0.744\,\tiny{(1253)} \\
RED-SDP & 0.824\,\tiny{(84)} & 0.745\,\tiny{(258)} & \textbf{0.654}\,\tiny{(2878$^{\ast}$)} & 0.662\,\tiny{(6000$^{\ast}$)} & 0.668\,\tiny{(12000$^{\ast}$)} \\
PnP-PGD-SDP & 0.822\,\tiny{(84)} & 0.739\,\tiny{(274)} & 0.667\,\tiny{(3000$^{\ast}$)} & 0.676\,\tiny{(6000$^{\ast}$)} & 0.682\,\tiny{(12000$^{\ast}$)} \\
\texttt{DDIR} ($m=1$) & \multicolumn{5}{c}{0.844\,\tiny{(75)} \ (independent of $m$)} \\
\midrule
\multicolumn{6}{l}{relative error of \texttt{SDIR} to the exact-data limit $\hat u$}\\ \midrule
\texttt{SDIR}, finer-grid data & 0.640 & 0.501 & 0.349 & 0.240 & 0.157 \\
\texttt{SDIR}, same-grid data & 0.633 & 0.505 & 0.354 & 0.243 & 0.158 \\
\midrule
\multicolumn{6}{l}{relative error to $u^\dagger$, data from the reconstruction grid}\\ \midrule
\texttt{SDIR}, same-grid data & 0.766 & 0.707 & 0.647 & 0.602 & 0.570 \\
\bottomrule\end{tabular}

\end{table}

\section{Further numerical results}\label{sec:suppnum}

\subsection{Verification of theoretical assumptions}\label{ssec:num_check}
We summarise to what extent the experiments are covered by the theory.
\begin{itemize}
\item \emph{Noise and tolerance.} Assumption~\ref{assump:iid} and (T1)--(T3) hold by construction.
\item \emph{Forward operators.} Deblurring is linear, so (A1)--(A4) hold with $\kappa=0$. For phase retrieval, the TCC holds locally around $u^\dagger$ if no projection of $u^\dagger$ vanishes (Remark~\ref{rem:ass_A}). This fails for the rays that miss the phantom (about $10\%$ of the rows), so for this example the TCC is assumed rather than verified, and the constants are not chosen to satisfy \eqref{eq:C_DDIR}.
\item \emph{Denoisers.} The TV proximal map satisfies (D1) and (D3), and the learned denoiser satisfies (D1) approximately. Neither denoiser satisfies (D2) exactly. For phase retrieval with $s=0.5$, $\{\alpha_n\}$ is not summable, so Theorem~\ref{thm:inexact_main} does not apply directly. The choice $s=1.1$, which it covers, is examined in Section~\ref{ssec:num_verify}.
\item \emph{The event $\mathcal E_m$.} For deblurring with the parameters of Table~\ref{tab:setup}, $\gamma=\gamma_0=0.5$ and $\nu_0\nu_1=0.2$, so that $\mathcal C_D>0$ requires $\vartheta>10$, while $\tau_m\le1.25$ for $m\le1024$. Membership in $\mathcal E_m$ would then require $\|\bar\eta^m\|\sqrt m/z_m\le\tau_m/\vartheta<0.14$, whereas we observe values in $[0.98,1.03]$. Hence the second condition of $\mathcal E_m$ is violated in all runs, and Lemma~\ref{lem:dDDIR_monotonicity} and Theorem~\ref{thm:dDDIR_termination} are not certified by these experiments. The observed behaviour (monotone error decay, termination in all runs) is nevertheless what the theory predicts.
\end{itemize}
The last point is a genuine tension between theory and practice. The theory needs $\tau_m/\vartheta$ above the concentration level of $\|\bar\eta^m\|\sqrt m/z_m$ (about $1$ for high-dimensional data), while practice prefers $\tau_m$ close to $1$. For $\kappa=0$, the restriction on $\vartheta$ can be relaxed by smaller step constants. With $\gamma_0=0.25$, $\nu_0=0.1$ and $\nu_1=0.2$, the condition $\mathcal C_D>0$ reads $0.25(1-1/\vartheta)>0.0825$, i.e.\ $\vartheta>1.49$, and covering the observed ratios requires $\tau_m\ge1.49\cdot1.03$, so that $\tau_0=1.7$ suffices for every $m$. Section~\ref{ssec:num_verify} compares this theory-compliant setting with the tuned one.

\subsection{Verification of the theoretical results}\label{ssec:num_verify}

\subsubsection{Theory-compliant parameters}
For deblurring, we rerun \; \texttt{SDIR} with $\gamma_0=0.25$, $\nu_0=0.1$, $\nu_1=0.2$ and $\tau_0=1.7$ (all other parameters as in Table~\ref{tab:setup}), for which $\mathcal C_D>0$ with $\vartheta=1.51$, and record the fraction of runs in which $\mathcal E_m$ occurs, together with the error and the stopping index. Table~\ref{tab:compliant} compares this setting with the tuned one. With the theory-compliant parameters, $\mathcal E_m$ occurs in all runs, so that Lemma~\ref{lem:dDDIR_monotonicity} and Theorem~\ref{thm:dDDIR_termination} apply to every run. 

\begin{table}[t]
\centering\scriptsize\setlength{\tabcolsep}{3pt}
\caption{Deblurring: theory-compliant parameters versus the tuned parameters (5 noise realizations). Fraction of runs in $\mathcal E_m$, mean relative error and mean stopping index. For the tuned parameters, $\mathcal C_D>0$ requires $\vartheta>10$.}
\label{tab:compliant}
\begin{tabular}{lccccc}\toprule
 & $m=4$ & $m=16$ & $m=64$ & $m=256$ & $m=1024$ \\ \midrule
$\tau_0=1.7$, $\vartheta=1.51$: fraction in $\mathcal{E}_m$ & 1.00 & 1.00 & 1.00 & 1.00 & 1.00 \\
$\tau_0=1.7$, $\vartheta=1.51$: rel.\ error ($n_{\rm dp}$) & 0.1133 (9) & 0.0946 (11) & 0.0837 (15) & 0.0741 (21) & 0.0640 (35) \\
$\tau_0=1.02$ (tuned): fraction in $\mathcal{E}_m$ & 0.00 & 0.00 & 0.00 & 0.00 & 0.00 \\
$\tau_0=1.02$ (tuned): rel.\ error ($n_{\rm dp}$) & 0.0853 (6) & 0.0779 (8) & 0.0684 (224) & 0.0613 (35) & 0.0550 (59) \\
\bottomrule\end{tabular}

\end{table}

\subsubsection{Monotonicity, termination and stability}
For every run, we \; count the indices $j<n_{\rm dp}$ with $\|u^m_{j+1}-u^\dagger\|>\|u^m_j-u^\dagger\|$ (Lemma~\ref{lem:dDDIR_monotonicity}), and we compare $n_{\rm dp}$ with the bound \eqref{eq:n_star_bound} of Theorem~\ref{thm:dDDIR_termination}, in the deblurring problem, where all constants are known. For fixed $j\in\{5,20\}$, we compute $\mathbb E\|u_j^m-u_j\|^2$ (Lemma~\ref{lem:L2_stability}). Figure~\ref{fig:verify} shows the results. For the theory-compliant parameters, the error decreases monotonically in every run (0 violations), and the stopping index and the sum of the squared residuals satisfy the bounds of Theorem~\ref{thm:dDDIR_termination} and Lemma~\ref{lem:dDDIR_monotonicity}(iii) in every run. The termination bound is, however, pessimistic by several orders of magnitude, since $\mathcal C_D$ is small. For the tuned parameters, which lie outside the range of the theory, the error is monotone for all $m$ except $m=64$. There, the iteration performs about 224 iterations close to the stationary point described in Section~\ref{ssec:num_semi}, and the error oscillates slightly (427 increases in total over the realizations), while its final value is still well below that of Landweber-SDP. The mean-square stability error \(\mathbb E\|u_j^m-u_j\|^2\) exhibits an approximately \(m^{-1}\) decay rate, consistent with the expected behavior of a linear forward operator. In particular, for \(j=5\), the error decreases by a factor of 17.1 as \(m\) increases from 64 to 1024.

\subsubsection{Ablations}
To assess the role of (D1), we repeat the deblurring experiment with the network obtained after the first training stage, i.e.\ without the monotonicity penalty. To assess the role of $\{\alpha_n\}$, we vary $s\in\{0.1,0.5,1.1,1.5\}$ for phase retrieval. For $s>1$, the sequence is summable and Theorem~\ref{thm:inexact_main} applies although (D2) fails. Table~\ref{tab:ablation} reports the results. Without the monotonicity penalty, the error of \texttt{SDIR} increases at every $m$, e.g.\ from $0.0550$ to $0.0599$ at $m=1024$, which indicates that (D1) matters in practice. For phase retrieval, $s=0.1$ stagnates at the budget for large $m$, $s=0.5$ gives the smallest errors ($0.078$ at $m=1024$), and the summable choices $s\in\{1.1,1.5\}$ terminate in all runs with somewhat larger errors ($0.095$ and $0.103$ at $m=1024$), since the denoiser is switched off early. Thus, a summable sequence $\{\alpha_n\}$ guarantees termination, in agreement with Theorem~\ref{thm:inexact_main}, while a moderately decaying sequence is a good practical compromise.

\begin{table}[t]
\centering\scriptsize\setlength{\tabcolsep}{3pt}
\caption{Ablations: mean relative error and mean stopping index (5 noise realizations for deblurring, 5 for phase retrieval). An asterisk indicates that the majority of runs reached the budget.}
\label{tab:ablation}
\begin{tabular}{llccc}\toprule
Problem & Variant & $m=16$ & $m=256$ & $m=1024$ \\ \midrule
Deblurring & CNN with (D1) penalty & 0.0779 (8) & 0.0613 (35) & 0.0550 (59) \\
 & CNN, MSE training only & 0.0817 (7) & 0.0664 (25) & 0.0599 (49) \\
\midrule
Phase retrieval & $s=0.1$ & 0.349 (2000$^{\ast}$) & 0.341 (4000$^{\ast}$) & 0.332 (8000$^{\ast}$) \\
 & $s=0.5$ & 0.198 (304) & 0.100 (993) & 0.078 (1394) \\
 & $s=1.1$ & 0.229 (162) & 0.124 (590) & 0.095 (1108) \\
 & $s=1.5$ & 0.233 (156) & 0.130 (581) & 0.103 (1120) \\
\bottomrule\end{tabular}

\end{table}


\end{document}